\documentclass[a4paper,12pt]{article}
\usepackage{amssymb}
\usepackage{amsmath}
\usepackage{amscd}
\usepackage[arrow,matrix]{xy}
\usepackage[bookmarksnumbered,colorlinks,linkcolor=black,citecolor=black,urlcolor=black]{hyperref}
\usepackage{mathtools}
\usepackage{indentfirst} 

\usepackage{tikz-cd}
\usepackage{tikz}

\newtheorem{theo}{Theorem}[section]
\newtheorem{prop}[theo]{Proposition}
\newtheorem{lem}[theo]{Lemma}
\newtheorem{cor}[theo]{Corollary}
\newtheorem{defi}[theo]{Definition}
\newtheorem{rem}[theo]{Remark}
\newtheorem{exe}[theo]{Exercise}
\newtheorem{exa}[theo]{Example}
\newtheorem{conj}[theo]{Conjecture}
\newtheorem{ques}[theo]{Question}

\newcommand{\bthe}{\begin{theo}}
\newcommand{\ble}{\begin{lem}}
\newcommand{\bpr}{\begin{prop}}
\newcommand{\bco}{\begin{cor}}
\newcommand{\bde}{\begin{defi}}
\newcommand{\ethe}{\end{theo}}
\newcommand{\ele}{\end{lem}}
\newcommand{\epr}{\end{prop}}
\newcommand{\eco}{\end{cor}}
\newcommand{\ede}{\end{defi}}
\newcommand{\brem}{\begin{rem}}
\newcommand{\erem}{\end{rem}}

\newcommand{\bexe}{\begin{exe}}
\newcommand{\eexe}{\end{exe}}

\newcommand{\bexa}{\begin{exa}}
\newcommand{\eexa}{\end{exa}}

\newcommand{\bconj}{\begin{conj}}
\newcommand{\econj}{\end{conj}}
\newcommand{\bques}{\begin{ques}}
\newcommand{\eques}{\end{ques}}

\def \id {{\rm id}}

\def \Br {{\rm{Br}}}

\def \Ga {{\Gamma}}
\def \R {{\mathbb{R}}}
\def \Pic {{\rm {Pic}}}

\def \div {{\rm{div}}}
\def \Gal {{\rm{Gal}}}
\def \Ker {{\rm{Ker}}}

\def \Im {{\rm {Im}}}

\def \A{{\mathbb A}}
\def \P{{\mathbb P}}

\def \dim {{\rm{dim}}}

\def \Pic {{\rm {Pic}}}

\def\ov{\overline}

\def \Z {{\mathbb Z}}
\def \Q {{\mathbb Q}}
\def \F {{\mathbb F}}

\def \val {{\rm{val}}}
\def \discr{{\rm discr}}

\def \H {{\rm H}}

\def\lra{\longrightarrow}

\def \s {{\rm s}}

\def\inv{{\rm inv}}
\def\Kum{{\rm Kum}}

\def\val{{\rm val}}

\def\Sel{{\rm Sel}}
\def\Ga{\Gamma}

\def\e{\varepsilon}
\def\et{{\rm{\acute et}}}

\def\m{{\mathfrak m}}

\def\fH{{\mathfrak H}}

\def\fS{{\mathfrak S}}

\def\v{{\mathbf{v}}}
\def\vert{{\rm vert}}

\def\m{{\mathbf m}}

\DeclareFontEncoding{OT2}{}{} 
\DeclareTextFontCommand{\textcyr}{\fontencoding{OT2}\fontfamily{wncyr}\fontseries{m}\fontshape{n}\selectfont}

\newcommand{\Sha}{\textcyr{Sh}}

\usepackage[textheight=220mm,textwidth=150mm]{geometry}

\title{Hasse principles from BSD for small Selmer corank}
\author{Jean-Louis Colliot-Th\'el\`ene and Alexei N. Skorobogatov}

\date{\today}
\begin{document} 
\maketitle

\begin{abstract}
\noindent We discuss conditional results on the Hasse principle obtained by Swinnerton-Dyer's
method that became unconditional after the proof by OpenAI of 
the Birch and Swinnerton-Dyer conjecture for elliptic curves over $\Q$
of Selmer corank at most 1. The Hasse principle with the Brauer--Manin obstruction is
established for explicit families of Kummer surfaces and quartic
del Pezzo surfaces of Picard rank 1 over $\Q$.
\end{abstract}

\tableofcontents

\section*{Introduction}

It is a fundamental problem to give a criterion for solubility of Diophantine equations
in rational numbers in a given class of such equations or, equivalently, for the existence of $\Q$-points
in a given class of algebraic varieties. 
In this paper we deal with two such classes: quartic del Pezzo surfaces
and K3 surfaces. We are interested in the Hasse principle: given
the existence of points in all completions of $\Q$, we ask about the existence of $\Q$-points.
It is well-known that the Hasse principle can be obstructed by the Brauer group $\Br(X)$, so a
more appropriate question is to ask about the existence of $\Q$-points when $X$ has 
local points in all completions of $\Q$ such that the global reciprocity conditions
given by the elements of $\Br(X)$ are satisfied. Positive answers are expected for both of these classes.
\begin{itemize}
\item For geometrically rational surfaces
this was conjectured by the first named author and J.-J. Sansuc in \cite{CTSa80}. This conjecture
is known for quartic del Pezzo surfaces of Picard rank at least 2 by work of
the first named author, Sansuc and Swinnerton-Dyer \cite{CTSaSD84, CT90} and 
Salberger \cite{S88, S03}. 
In contrast, for quartic del Pezzo surfaces of Picard rank 1 only conditional results are known
\cite{SD95, CSS98, Wit07, MS26}.
\item
For K3 surfaces this was conjectured by the second named author in \cite{Sk09}. Again,
only conditional results are known in the direction of this conjecture, see 
\cite{CSS98,SSD05, HS16, Har19, Mor25, MS26}.
\end{itemize}

In both cases, conditional results were obtained by a method invented by Swin\-nerton-Dyer 
\cite{SD95} that can be described as a combination of fibration and descent techniques. 
Let us give a short account of this method.

Let $k$ be a number field. Consider a dominant proper morphism $\pi\colon X\to\P^1_k$ such that
the smooth fibres of $\pi$ satisfy the Hasse principle with the Brauer--Manin obstruction.
This property is known for projective homogeneous
varieties of connected linear algebraic groups (e.g., for conics) and for homogeneous spaces
of abelian varieties with finite Tate--Shafarevich groups (e.g., for curves of genus 1).
Assuming that $X$ has
local points in all completions of $k$ such that the global reciprocity conditions
given by the Brauer group of $X$ are satisfied, one would like to prove the existence
of a smooth $k$-fibre of $\pi$ with the same property.

The difficulty of proving this increases with 
the number of singular geometric fibres of $\pi$.
If this number is at most 2, then 
some of the number-theoretic issues can be resolved by 
Dirichlet's theorem on primes in an arithmetic progression. This is the case
for the universal family of quadratic twists that arises in the applications of 
the fibration method to Kummer surfaces.

If the number of singular geometric fibres of $\pi$ is bigger than 2, 
conditional results were obtained assuming Schinzel's Hypothesis (H). 
When $k=\Q$, in some cases Hypothesis (H) can be replaced by the theorem of
Green, Tao, and Ziegler in additive combinatorics. This led to
unconditional results for the total space
of a family of homogeneous spaces of connected linear
groups with an arbitrary number of singular
fibres, when all of them are above $\Q$-rational points of $\P^1_{\Q}$, see
\cite{BMS}, \cite{HSW}.

Now suppose that the smooth fibres of $\pi\colon X\to\P^1_k$ are curves of genus 1.
Swinnerton-Dyer's strategy is to look for an everywhere locally soluble $k$-fibre $X_m$ 
such that the relevant Selmer group of its Jacobian $E$ is as small as possible.
Assuming that $\Sha(E)$ is finite, the non-degeneracy of the Cassels--Tate
alternating bilinear form on $\Sha(E)$ implies that the order of
the relevant subgroup of $\Sha(E)$ is a square, hence this subgroup is trivial if its
order is too small to be a square.
The class of $X_m$ in $\Sha(E)$ is then zero, hence $X_m$ has a $k$-point. 
This step can be described as the descent part of the method.

A systematic development of Swinnerton-Dyer's method, conditional on both the
finiteness of the Tate--Shafarevich groups and Schinzel's Hypothesis (H), was given in
our joint work with Swinnerton-Dyer \cite{CSS98}. It was substantially extended by Wittenberg in
his thesis \cite{Wit07}.
 It led to conditional results  on the Hasse principle 
for quartic del Pezzo surfaces \cite[\S 3.2]{CSS98}, which was the
original motivation of \cite{SD95}. A much more general result for such surfaces is 
\cite[Th\'eor\`eme 3.36]{Wit07}.

As was mentioned above, Swinnerton-Dyer's method can be applied to Kummer surfaces without
the need for Schinzel's Hypothesis (H). This is why all known results on the Hasse principle for Kummer surfaces obtained by this method
depend only on the finiteness of the relevant Tate--Shafarevich groups.

\medskip

In October 2026, OpenAI posted proofs \cite{1,2} 
of the Birch and Swinnerton-Dyer conjecture, including the finiteness of Tate--Shafarevich groups,
for elliptic curves over $\Q$ with $p^{\infty}$-Selmer corank at most 1.
In this paper, we describe unconditional results on the Hasse principle for 
quartic del Pezzo surfaces of Picard rank~1 and Kummer surfaces over $\Q$ that are 
consequences of this announcement and previously known conditional results.
 
 In Section 1, we spell out some consequences of the OpenAI theorem for elliptic curves 
 over $\Q$ with  small $p$-Selmer group. The form in which we apply this theorem in our paper is
 Corollary  \ref{maincor}.
  
In Section 2, we show how Corollary  \ref{maincor} immediately gives the Hasse principle
for the Kummer surfaces considered by
Swinnerton-Dyer, Harpaz, and the second named author \cite{SSD05, HS16, Har19}.
These are the first unconditional cases of the Hasse principle for K3 surfaces.
 
In Section 3, we use the theorem of Green, Tao, and Ziegler
to obtain the Hasse principle with the Brauer--Manin obstruction 
for certain classes of surfaces with a pencil of curves of genus 1
over $\Q$ studied in \cite{CSS98},  with an arbitrary  number of
geometric singular fibres all of which are above $\Q$-points of the base, see Theorem \ref{f}.
Applications include some quartic del Pezzo surfaces, K3 surfaces not isomorphic to Kummer surfaces, and more general elliptic surfaces.
The proof follows the same path as in \cite{CSS98}, but requires additional work. 
  
  In Section 4, we deduce from the results of Section 3 the Hasse principle
 for some families of quartic del Pezzo surfaces. These are the first unconditional
 results for such surfaces of Picard rank 1.

In this paper we did not try to explore all possible results on the Hasse principle in the literature that
could be made unconditional by combining the OpenAI theorem and the
Green--Tao--Ziegler theorem. In particular, it is possible that such results could be
deduced from \cite{BS}, \cite{CT01}, \cite{Wit07}.

\medskip
 
We assume familiarity with  the basic theory of elliptic curves over
number fields. For a smooth, projective, geometrically integral variety $X$ over 
a number field $k$, we have inclusions
$$ X(k) \subset X({\bf A}_{k})^{\Br} \subset X({\bf A}_{k}),$$
where $ X({\bf A}_{k})^{\Br} $ is the subset of $X({\bf A}_{k})=\prod_v X(k_v)$
consisting of the elements orthogonal to the Brauer group $\Br(X)$ with respect to 
the Brauer--Manin pairing
$$   X({\bf A}_{k}) \times \Br(X) \to \Q/\Z.$$
We refer to \cite{CTS21} for the basic theory of the Brauer group and the Brauer--Manin obstruction.

\medskip

\noindent {\bf AI disclosure}  
The results of this paper naturally extend the work of the authors 
and their collaborators over many years, first and foremost of Peter Swinnerton-Dyer.
His intuition has been vindicated with the recent proof of
special cases of the Birch--Swinnerton-Dyer conjecture by OpenAI.  
The technical adaptation of these earlier results 
was achieved  in close interaction with ChatGPT-6.2 Astra.
The writing of this paper and the responsibility for its results are entirely our own.

\section{Selmer groups}

Let $A$ be an abelian variety over a number field $k$.
Let $p$ be a prime and let $n$ be a positive integer. 
The multiplication by $p^n$ map $A\to A$ gives rise to the exact sequence
$$0\to A(k)/p^n\to \H^1(k,A[p^n])\to \H^1(k,A)[p^n]\to 0.$$
Restricting to the elements that go to zero in $\H^1(k_v,A)$ for all completions $k_v$
of $k$, gives an exact sequence linking the Selmer group $\Sel_{p^n}(A)$
to the Shafarevich--Tate group $\Sha(A)$:
\begin{equation}
0\to A(k)/p^n\to \Sel_{p^n}(A)\to \Sha(A)[p^n]\to 0. \label{odin}
\end{equation}
Define $\Sel_{p^\infty}(A)=\varinjlim\Sel_{p^n}(A)$. 
By the exactness of the inductive limit 
we obtain from (\ref{odin}) the exact sequence
\begin{equation}
0\to A(k)\otimes\Q_p/\Z_p\to \Sel_{p^\infty}(A)\to \Sha(A)[p^\infty]\to 0. \label{dva}
\end{equation}
The canonical maps from the terms of (\ref{odin}) with $n=1$ to the corresponding terms
 of (\ref{dva}) give a commutative diagram with exact rows
\begin{equation}\begin{split}
\xymatrix{0\ar[r]& A(k)/p\ar[r]\ar[d]&\Sel_{p}(A)\ar[r]\ar[d]&\Sha(A)[p]\ar[r]\ar[d]^\id&0\\
0\ar[r]& (A(k)\otimes\Q_p/\Z_p)[p]\ar[r]& \Sel_{p^\infty}(A)[p]\ar[r]& \Sha(A)[p]\ar[r]&0}
\label{diagram}
\end{split}\end{equation}
The left-hand vertical map is surjective with kernel $A(k)[p^\infty]/p$. Applying the snake lemma we
obtain an exact sequence
\begin{equation}
0\to A(k)[p^\infty]/p\to \Sel_{p}(A)\to \Sel_{p^\infty}(A)[p]\to 0.\label{tri}
\end{equation}
Note that $\Sel_{p^n}(A)$ is finite for all $n\geq 1$, hence $\Sel_{p^\infty}(A)$
is a $p$-primary torsion group. From (\ref{tri}) we see that $\Sel_{p^\infty}(A)[p]$
is finite. This implies that $\Sel_{p^\infty}(A)$ has finite cotype, that is,
$\Sel_{p^\infty}(A)\cong(\Q_p/\Z_p)^r\oplus F$, where
$r\geq 0$ and $F$ is a finite abelian group. The integer $r$ is called the {\em corank} of 
$\Sel_{p^\infty}(A)$. 

The abelian group $A(k)[p^\infty]$ is finite, so
$\dim_{\F_p}A(k)[p^\infty]/p=\dim_{\F_p}A(k)[p]$. Then the exact sequence (\ref{tri}) gives
\begin{equation}
r\leq \dim_{\F_p}\Sel_{p}(A)-\dim_{\F_p}A(k)[p]. \label{chetyre}
\end{equation}

Now let $A=E$ be an elliptic curve. Then we have the alternating bilinear Cassels--Tate pairing
$$\Sha(E)\times\Sha(E)\to\Q/\Z.$$
The kernel of this pairing contains the divisible subgroup $\Sha(E)_\div$ of $\Sha(E)$. 

Let $\Sha(E)[p]^\circ$ be the kernel of the restriction of the Cassels--Tate pairing to 
$\Sha(E)[p]$. Let $\Sel_{p}(E)^\circ$ be the preimage of $\Sha(E)[p]^\circ$
in $\Sel_{p}(E)$ via the surjective map of (\ref{odin}) with $A=E$ and $n=1$.
Thus we have a commutative diagram with exact rows
\begin{equation}\begin{split}
\xymatrix{0\ar[r]& E(k)/p\ar[r]\ar[d]&\Sel_{p}(E)^\circ\ar[r]\ar[d]&\Sha(E)[p]^\circ
\ar[r]\ar@{^{(}->}[d]&0\\
0\ar[r]& (E(k)\otimes\Q_p/\Z_p)[p]\ar[r]& \Sel_{p^\infty}(E)[p]\ar[r]& \Sha(E)[p]\ar[r]&0}
\label{circ}
\end{split}\end{equation}

The following lemma gives a slightly stronger version of (\ref{chetyre}).

\ble \label{lemma1}
We have 
$r\leq \dim_{\F_p}\Sel_{p}(E)^\circ-\dim_{\F_p}E(k)[p].$
\ele
{\em Proof.} 
The Cassels--Tate pairing is trivial on 
$\Sha(E)[p^\infty]_\div$, hence $\Sha(E)[p]^\circ$ contains 
$(\Sha(E)[p^\infty]_\div)[p]$. Then (\ref{circ}) and (\ref{tri}) show that 
$$\dim_{\F_p}\Sel_{p}(E)^\circ-\dim_{\F_p}E(k)[p]\geq 
{\rm cork}(E(k)\otimes\Q_p/\Z_p)+{\rm cork}(\Sha(E)[p^\infty]_\div).$$
The right hand side is equal to $r$ by (\ref{dva}). \hfill $\Box$

\bthe \label{main}
Let $p$ be a prime. Let $E$ be an elliptic curve over $\Q$ such that 
$$\dim_{\F_p}\Sel_{p}(E)^\circ-\dim_{\F_p}E(\Q)[p] \leq 1.$$
Then $\Sha(E)$ is finite.
\ethe
{\em Proof.} Lemma \ref{lemma1} implies that 
$\Sel_{p^\infty}(E)$ has corank at most $1$. Then the theorem follows from
\cite[Theorem 1.1]{1} for $p=2$ and from \cite[Theorem 1.1]{2} for an arbitrary prime $p$.
\hfill $\Box$

\medskip

Part (ii) of the following corollary was originally pointed out by Swinnerton-Dyer.
Part (i) was first used by Harpaz in \cite{Har19}.

\bco\label{maincor}
Let $p$ be a prime. Let $E$ be an elliptic curve over $\Q$.

{\rm (i)} If $s^\circ:=\dim_{\F_p}\Sel_{p}(E)^\circ- \dim_{\F_p}E(\Q)[p]\leq 1$,
then $\Sha(E)[p]^\circ=0$ and the Mordell--Weil rank of $E$ is $s^\circ$.

{\rm (ii)} If $s:=\dim_{\F_p}\Sel_{p}(E)- \dim_{\F_p}E(\Q)[p]\leq 1$,
then $\Sha(E)[p]=0$ and the Mordell--Weil rank of $E$ is $s$.
\eco
{\em Proof.} Let $\rho$ be the rank of $E(\Q)$. We have  non-canonical isomorphisms 
$E(\Q) \simeq \Z^{\rho} \oplus E(\Q)_{\rm tors}$ and $E(\Q)_{\rm tors}/p \simeq E(\Q)[p]$.
In both  cases (i) and (ii) we can apply Theorem \ref{main}, so $\Sha(E)$ is finite.
Thus the alternating bilinear Cassels--Tate pairing on $\Sha(E)[p^\infty]$ is non-degenerate.
This implies that $\Sha(E)[p^\infty]$ is the direct sum of abelian groups of the form
$(\Z/p^n)\times(\Z/p^n)$, equipped with the pairing 
$$\langle (x,y), (x',y')\rangle=(xy'-yx')/p^n\bmod\Z\in\Q/\Z,$$ 
so that the Cassels--Tate pairing on $\Sha(E)[p^\infty]$ is their orthogonal direct sum. This implies that both $\dim_{\F_{p}}\Sha(E)[p]$ and
$\dim_{\F_{p}}\Sha(E)[p]^\circ$ are even.

Let us prove (i). From the top sequence of (\ref{circ}) we obtain 
$$\dim_{\F_p}\Sel_{p}(E)^\circ= \rho + \dim_{\F_p}E(\Q)[p] +  \dim_{\F_p}\Sha(E)[p]^\circ,$$
hence $s^\circ = \rho +\dim_{\F_p}\Sha(E)[p]^\circ$. In particular, $\dim_{\F_p}\Sha(E)[p]^\circ \leq 1$.
 We thus obtain $\Sha(E)[p]^\circ=0$ and $\rho=s^\circ$.

Let us prove (ii). In this case we have
$$\dim_{\F_p}\Sel_{p}(E)= \rho + \dim_{\F_p}E(\Q)[p] +  \dim_{\F_p}\Sha(E)[p],$$
hence $s = \rho +\dim_{\F_p}\Sha(E)[p]$. In particular, $\dim_{\F_p}\Sha(E)[p] \leq 1$, thus
$\Sha(E)[p]=0$ and $\rho=s$. \hfill $\Box$

\section{Kummer surfaces of product type over $\Q$}

Let $E_1$ and $E_2$ be elliptic curves over $\Q$. For $i=1,2$ let $\alpha_i\in \H^1(\Q,E_i[2])$.
Choose a torsor $Z_i$ over $\Q$ with structure group $E_i[2]$ and cohomology class $\alpha_i$.
Then $C_i:=(Z_i\times E_i)/E_i[2]$ is a smooth projective curve over $\Q$ of genus 1
which is a torsor for $E_i$, so that $E_i$ is the Jacobian of $C_i$. 
The projection $C_i\to E_i$ is the quotient by the action of $E_i[2]$, and is traditionally referred
 to as a 2-{\em covering} of $E_i$.
The involution $[-1]\colon E_i\to E_i$ induces an involution on $C_i$
which we denote by $\iota_i$. Let $X=\Kum(C_1\times C_2)$ be the minimal desingularisation
of the quotient of $C_1\times C_2$ by the diagonal involution $(\iota_1,\iota_2)$. 
This is a smooth, projective surface called a {\em Kummer surface of product type}.

For example, for $i=1,2$ let $f_i(x)\in\Q[x]$ be a separable polynomial of degree $4$
and let $C_i$ be the smooth projective curve of genus 1 with affine equation $y^2=f_i(x)$. 
We denote by $h$ the map $C_i\to\P^1_\Q$ sending $(x,y)$ to $x$. 
The Jacobian $E_i$ of $C_i$ is the elliptic curve given by $z^2=g_i(t)$, where 
$g_i(t)$ is the cubic resolvent of $f_i(x)$. (Explicitly, the cubic resolvent of 
$ax^4 + cx^2 + dx + e$ is
$t^3-27It-27J$, where $I = 12ae + c^2$ and $J = 72ace-27ad^2-2c^3$.)
The quotient $C_i/(E_i[2])$ is naturally isomorphic to the degree 2 component of the Picard scheme
${\bf Pic}_{C_i/k}$. 
The double of any of the branch points of $h$ is a $k$-point of ${\bf Pic}^2_{C_i/k}$.
We use this point to define an isomorphism $C_i/(E_i[2])\cong E_i$.
The preimage of $0\in E_i(\Q)$ in $C_i$ is the branch locus of $h$; this is a torsor $Z_i$
for $E_i[2]$ that lifts $C_i$. The involution 
$\iota_i\colon C_i\to C_i$ sends $(x,y)$ to $(x,-y)$, and so the Kummer surface
$X=\Kum(C_1\times C_2)$ has affine equation
$$y^2 = f_1(x_1)f_2(x_2).$$

We now list conditional results on the Hasse principle for Kummer surfaces of product type
that become unconditional in view of Theorem \ref{main}. The same method usually gives
results also for Kummer varieties of higher dimension, see \cite{HS16, Har19}. Here we restrict
ourselves to the case of dimension 2.

Work of Harpaz and Skorobogatov \cite{HS16} treats `algebraically generic' polynomials 
$f_1(x), f_2(x)$. Below $\delta_{ij}$ is Kronecker's delta.

\bthe \label{uno}
Suppose that $f_1(x)$ and $f_2(x)$ are irreducible, and each has Galois group $S_4$.  
Let $p_1\neq p_2$ be primes not
equal to $2$ or $3$ such that for all $i, j \in\{1,2\}$ the coefficients of $f_i(x)$ are integral at $p_j$
and $\val_{p_j}(\discr(f_i(x)))=\delta_{ij}$. If $X$
is everywhere locally soluble, then $X$ has a Zariski dense set of $\Q$-points.
\ethe
{\em Proof.} This follows from Corollary \ref{maincor} (ii) and \cite[Theorem A]{HS16}. \hfill $\Box$

\brem{\rm
The local conditions in Theorem \ref{uno} imply that the splitting fields of $f_1(x)$ and $f_2(x)$
are linearly disjoint over $\Q$, see \cite[Proof of Corollary 2.4, p.~821]{HS16}. 
By \cite[Corollary 5.2]{SZ17}, this fact and
the assumption on the Galois groups of $f_1(x)$ and $f_2(x)$ give an implication
$$X({\bf A}_\Q)\neq\emptyset \ \Longrightarrow \ X({\bf A}_\Q)^\Br\neq\emptyset,$$
which explains why $\Br(X)$ does not show up in the statement of Theorem \ref{uno}.
}\erem

Next we consider the case when $E_1(\Q)[2]\cong E_2(\Q)[2]\cong(\Z/2)^2$. Then
$E_i$ can be given by the equation
$$y^2=(x-c^{(i)}_1)(x-c^{(i)}_2)(x-c^{(i)}_3),$$
where $c^{(i)}_1,c^{(i)}_2, c^{(i)}_3$ are distinct integers, for $i=1,2$.
The primes of bad  reduction of $E_i$ are among the primes dividing the discriminant
$$\Delta^{(i)}=(c^{(i)}_1-c^{(i)}_2)(c^{(i)}_2-c^{(i)}_3)(c^{(i)}_3-c^{(i)}_1).$$
Let $\Sigma=\{c_k^{(i)}-c_l^{(i)}|i=1,2, \  (k,l)=(1,2), (2,3), (3,1)\}$.

A 2-covering $C_i$ of $E_i$ can be given by the equation of $E_i$ together with
$$y_1^2=m_1^{(i)}(x-c^{(i)}_1), \quad y_2^2=m_2^{(i)}(x-c^{(i)}_2),$$
for some non-zero integers $m_1^{(i)},m_2^{(i)}$.
Let $M\subset \Q^\times/\Q^{\times 2}$ be the subgroup
generated by the classes of $m_i^{(j)}$ for $i,j\in\{1,2\}$. 

Define the set of places of bad reduction of $X$ as the real place, the prime 2,
the odd primes of bad reduction of $E_1$ and $E_2$, and the odd primes where 
some $m_j^{(i)}$ has odd valuation, for $i,j=1,2$.

For a non-zero integer $a$ we write $E_i^a$ for the quadratic twist of $E_i$ by $a$. This is 
the elliptic curve whose equation is obtained from the equation of $E_i$
by replacing each $c^{(i)}_j$ with $ac^{(i)}_j$. The same procedure gives the equations
of the quadratic twist $C_i^a$, where the pair $(m_1^{(i)},m_2^{(i)})$ is the same as in the equations of $C_i$.

The following result is based on work of Skorobogatov and Swinnerton-Dyer \cite{SSD05}.
Its statement uses the following condition.

\medskip
 
\noindent{\bf Condition (E)} {\em 
For each place $v$ of bad reduction of $X$ there exists an $a_v\in\Q_v^\times$
such that $C_1^{a_v}(\Q_v)\neq\emptyset$, $C_2^{a_v}(\Q_v)\neq\emptyset$.
Moreover, for each $i=1,2$ and each element 
$m\in M\times M\subset(\Q^\times/\Q^{\times 2})^2$ other than $(1,1)$ and 
$(m_1^{(i)},m_2^{(i)})$ there is a place $w$ of bad reduction of $X$ such that
the $2$-covering of $E_i^{a_w}$ given by $m$ has no $\Q_w$-points.
}

\bthe \label{due}
Assume that $E_1(\Q)[2]\cong E_2(\Q)[2]\cong(\Z/2)^2$. In the above notation,
suppose that for $i,j\in\{1,2\}$ there exist odd primes $p_i^{(j)}$ not dividing
$m_1^{(1)}m_2^{(1)}m_1^{(2)}m_2^{(2)}$ and such that 
$p_i^{(j)}$ simply divides $c_k^{(j)}-c_l^{(j)}$, where $\{i,k,l\}=\{1,2,3\}$, but 
$p_i^{(j)}$ does not divide the other five entries of $\Sigma$.
Assume that Condition (E) holds. If $X$
is everywhere locally soluble, then $X$ has a Zariski dense set of $\Q$-points.
\ethe
{\em Proof.} In the proof of \cite[Theorem 1]{SSD05},
one produces quadratic twists $E_1^a$ and $E_2^a$, 
where $a\in\Q^\times$ is such that for $i=1,2$ we have
$\dim_{\F_2}\Sel_2(E_i^a)=3$ and $\Sel_2(E_i^a)$ is generated by $(m_1^{(i)},m_2^{(i)})$
and the image of $E_i^a(\Q)[2]$. By Corollary \ref{maincor}~(ii),
the curves $C_i^a\cong E_i^a$ have a Zariski dense set of $\Q$-points, for $i=1,2$. Since
$X=\Kum(C_1^a\times C_2^a)$, we conclude that $X(\Q)$ is Zariski dense in $X$.
\hfill $\Box$

\brem{\rm The assumptions of Theorem \ref{due} are closely related to the non-empti\-ness of
$X({\bf A}_\Q)^\Br$. Indeed,
 for any Kummer surface $X$ attached to a 2-covering of an abelian surface, the non-emptyness of $X({\bf A}_\Q)$ implies the existence of an element of 
$X({\bf A}_\Q)$ orthogonal to all the elements of odd order in $\Br(X)$, see
\cite[Theorem 3.3]{SZ17}.
In the situation of Theorem \ref{due}, the non-emptyness of $X({\bf A}_\Q)$ also implies
the existence of an element of $X({\bf A}_\Q)$ orthogonal to $\Br_1(X)+\Br(X)[2^\infty]$,
where $\Br_1(X)$ is the kernel of the natural map $\Br(X)\to\Br(X_{\ov\Q})$, see
\cite[Theorems A.1, A.2]{SSD05}.
}\erem

In a similar setting, the following theorem uses work of Harpaz \cite{Har19}.
The algebraic Brauer--Manin obstruction is the obstruction given by
the elements of $\Br(X)$ that go to zero in $\Br(X_{\ov\Q})$ under the natural restriction map.

\bthe \label{tre}
Assume that $E_1(\Q)[2]\cong E_2(\Q)[2]\cong(\Z/2)^2$. In the above notation,
assume that $\dim_{\F_2} M=4$ and that there are odd primes $p_i^{(j)}$, for $i=1,2,3$, $j=1,2$, not dividing
$m_1^{(1)}m_2^{(1)}m_1^{(2)}m_2^{(2)}$ and satisfying the following conditions.
\begin{itemize}
\item[{\rm (a)}] 
$p_i^{(j)}$ simply divides $c_k^{(j)}-c_l^{(j)}$, where $\{i,k,l\}=\{1,2,3\}$, but 
$p_i^{(j)}$ does not divide the other five entries of $\Sigma$.

\item[{\rm (b)}] For each $p_i^{(j)}$, $i=1,2,3$, $j=1,2$, at least one of 
$m_1^{(1)}, m_2^{(1)}, m_1^{(2)}, m_2^{(2)}$ is not a square at this prime.
\end{itemize}
\noindent Then the $2$-primary algebraic Brauer--Manin obstruction is the only obstruction
to the Hasse principle on~$X$. 
If $X(\Q)\neq\emptyset$, then $X$ has a Zariski dense set of $\Q$-points.
\ethe
{\em Proof.} We use \cite[Theorem 2.8, Remark 2.9]{Har19}. In the language of \cite{Har19},
condition $\dim_{\F_2} M=4$ gives non-degeneracy of 
$(m_1^{(1)}, m_2^{(1)}, m_1^{(2)}, m_2^{(2)})$. 
The divisibilities in (a) give the conditions involving the extended $2$-structures. 
Condition (b) says that $(m_1^{(1)}, m_2^{(1)}, m_1^{(2)}, m_2^{(2)})$ is non-zero at each prime $p_i^{(j)}$, as required in \cite[Theorem~2.8]{Har19}.

The proof of \cite[Theorem 2.8]{Har19} produces quadratic twists $E_1^a$ and $E_2^a$ 
such that for $i=1,2$ we have
$\dim_{\F_2}\Sel_2(E_i^a)^\circ=3$ and $\Sel_2(E_i^a)^\circ$ is generated by 
$(m_1^{(i)},m_2^{(i)})$ and the image of $E_i^a(\Q)[2]$. Using
Corollary \ref{maincor}~(i), we finish the proof as in the previous theorem.
\hfill $\Box$

\medskip

For a detailed comparison of Theorems \ref{due} and \ref{tre}, see \cite[Remark 2.10]{Har19}.

\section{Surfaces fibred into curves of genus 1 over~$\Q$}

\subsection{Statement of the main result}

In this section we apply Corollary \ref{maincor} (ii) to the main result of \cite{CSS98}
in the particular case when all singular fibres are $\Q$-rational. This allows us to remove the 
dependence on Schinzel's Hypothesis (H) by replacing it with
the following statement based on work of Green, Tao, and Ziegler in additive combinatorics.
 
\bthe \label{HSW} 
Suppose that we are given $(\lambda_p,\mu_p)\in(\Q_p)^2$ for $p$ in a finite set of primes $T$, 
and a positive real constant $C$. Let $e_1,\ldots,e_n$ be distinct
elements of $\Z_T:=\Z[T^{-1}]$.
Then there exist infinitely many pairs $(\lambda,\mu)\in(\Z_T)^2$ such that

{\rm (1)} $\lambda>C\mu>0$;

{\rm (2)} $(\lambda,\mu)$ is close to $(\lambda_p,\mu_p)$ in the $p$-adic topology for $p\in T$;

{\rm (3)} $\lambda-e_i\mu =p_i u_i$ with $u_i\in\Z_T^\times$, for $i = 1,\ldots , n$, where 
$p_1, \ldots, p_n$ are distinct primes not in $T$.
\ethe
{\em Proof.} This is \cite[Proposition 1.2]{HSW}. \hfill $\Box$

\medskip

Let us now recall the setting of \cite{CSS98}.
Let the elliptic surface $E \to\P^1_\Q$ be the minimal regular proper model of the elliptic curve 
$E_{\Q(t)}$ with equation
\begin{equation}
y^2=(x-c_1(t))(x-c_2(t))(x-c_3(t)), \label{E}
\end{equation}
where $c_i(t)\in\Q[t]$ are such that all three differences $c_i(t)-c_j(t)$ are completely split 
over $\Q$, have the same positive even degree and their product is square-free. 
Let $e_1,\ldots, e_n\in\Q$ be the roots of 
$$(c_1(t)-c_2(t))(c_2(t)-c_3(t))(c_3(t)-c_1(t)). $$
Write $U=\A^1_\Q\setminus\{e_1,\ldots,e_n\}$. 
The assumptions imply that $E\to\P^1_\Q$ is smooth over $U$
and has multiplicative reduction of type $I_2$ at $e_1,\ldots, e_n$.
Rewriting (\ref{E}) as 
\begin{equation}
y^2=x(x-(c_2(t)-c_1(t)))(x-(c_3(t)-c_1(t)))\label{E1}
\end{equation} 
we see that the fibre of $E\to\P^1_\Q$ at the point at infinity of $\P^1_\Q$
is given by (\ref{E1}) with the polynomials $c_2(t)-c_1(t)$ and $c_3(t)-c_1(t)$
replaced by their leading coefficients (which are distinct and non-zero).

Let $\v\colon \{e_1,\ldots, e_n\}\to (\Z/2)^2$ be the function defined by
$$\v(e_i)=\begin{cases}
(1,1), \ \text{if} \  t-e_i \ \text{divides} \  c_1(t)-c_2(t),\\
(0,1), \ \text{if} \  t-e_i \ \text{divides} \  c_2(t)-c_3(t),\\
(1,0), \ \text{if} \  t-e_i \ \text{divides} \  c_3(t)-c_1(t).
\end{cases}$$

Let $k$ be a field of characteristic zero, and let $t\in k$, $t\neq e_i$ for $i=1,\ldots,n$.
We fix an isomorphism $E_t[2]\cong(\Z/2)^2$ so that the map $\partial$ in the Kummer
exact sequence
$$0\to E_{t}(k)/2\xrightarrow{\partial}\H^1(k, E_{t}[2])\to\H^1(k,E_t)[2]\to 0$$
sends the point $(x,y)$ to $(x-c_1(t),x-c_2(t))$ when $x\neq c_1(t), c_2(t)$, and
\begin{eqnarray}\begin{split}\label{2-torsion}
\partial \big((c_1(t),0)\big)=&\big((c_1(t)-c_2(t))(c_1(t)-c_3(t)),c_1(t)-c_2(t)\big),\\
\partial \big((c_2(t),0)\big)=&\big(c_2(t)-c_1(t),(c_2(t)-c_1(t))(c_2(t)-c_3(t))\big).
\end{split}\end{eqnarray}

For a commutative ring $R$ we write $\fH(R)=(R^\times/R^{\times 2})^2$. 
If $2$ is invertible in $R$ and $\Pic(R)=0$, then $\fH(R)=\H^1_{\et}(R,(\Z/2)^2)$.

Valuation at $t-e_i$ induces a homomorphism
$$\val_{e_i}\colon\fH(\Q[U])\to(\Z/2)^2.$$ 
The image of an element of $\fH(\Q[U])$ will be called its {\em valuation vector} at $e_i$.
From (\ref{2-torsion}) we see that for $i=1,\ldots,n$ the composition
$$E_{t}(\Q(t)) \xrightarrow{\partial} \H^1(\Q(t), E_{t}[2]) \xrightarrow{\val_{e_i}} (\Z/2)^2,$$
induces a surjection $E_{t}(\Q(t))[2] \to (\Z/2)\v(e_i)$.

Let us write the elements of $\fH(\Q[U])$ as $\m=(m_1(t),m_2(t))$. Define 
$$\fS=\big\{\m\in\fH(\Q[U])\ |\ \val_{e_i}(\m)\in (\Z/2)\v(e_i)\big\}.$$
Similarly, the degree (i.e.~the valuation at infinity) induces a homomorphism
$$\val_{\infty}\colon\fH(\Q[U])\to(\Z/2)^2.$$ 
Define $\fS_0\subset\fS$ by the additional condition 
\begin{equation}
\val_{\infty}(\m)=\sum_{i=1}^n \val_{e_{i}}(\m)=0. \label{gamma}
\end{equation}
The group $\fS_0$ is called the {\em geometric
Selmer group} of $E_{\Q(t)}$. For $\m=(m_1(t),m_2(t))\in\fS_0$ 
let $X(\m)\to\P^1_\Q$ be the unique minimal
regular proper model of the 2-covering of $E_{\Q(t)}$ given by $\m$:
\begin{equation}
x-c_i(t)=m_i(t)y_i^2, \quad i=1,2,3, \quad m_3(t)=m_1(t)m_2(t). \label{XX}
\end{equation}
The meaning of $\fS_0$ is the following: this is the
group of 2-coverings of $E_{\Q(t)}$ such that 
$X(\m)\to\P^1_\Q$ is isomorphic to $E\to\P^1_\Q$ locally in the \'etale topology on the base
(see \cite[\S 4.2]{CSS98} for more details).
In particular, the fibre at infinity of $X(\m)\to\P^1_\Q$ is smooth.
For $i=1,\ldots,n$ the singular fibre $X(\m)_{e_i}$ is geometrically the union
of two conics meeting transversally in two points. The field of definition of these conics
has degree at most 2 over $\Q$. Let $\delta_i(\m)\in \Q^\times/\Q^{\times 2}$
be the class of this extension. 
By \cite[Lemma 2.2.1 (i)]{CSS98} each $\delta_i$ is a homomorphism
$\fS\to  \Q^\times/\Q^{\times 2}$ such that $\partial(E(U))\subset\Ker(\delta_i)$. Thus 
the kernel of the composed map
\begin{equation}
\fS_0\xrightarrow{(\delta_i)} (\Q^\times/\Q^{\times 2})^n\to
\oplus_{i=1}^n  \Q^\times/\langle\Q^{\times 2}, \delta_i(\m)\rangle \label{map}
\end{equation}
contains $\m$ and $\partial(E(U)[2])$, where we have $E(U)[2]=E(\Q(t))[2]$.
This kernel is finite \cite[Lemma 2.2.1 (v)]{CSS98}.

We now state the main result of this section. 
Its proof largely follows \cite{CSS98}, with an additional construction
required to enable the use of Theorem \ref{HSW}. 

\bthe \label{f}
With the above notation, let $\m\in\fS_0$ and $X=X(\m)$. 
Then $X({\bf A}_\Q)^{\Br_{\rm vert}}\neq\emptyset$ implies that $X$ has a Zariski dense set of $\Q$-points, provided that $\m$ satisfies the following

\smallskip

\noindent {\bf Condition (D)} The
 $\F_2$-vector space $\F_2\m+\partial(E(U)[2])$ has dimension $3$, and is equal to 
the kernel of the composed map in $(\ref{map})$.
\ethe

We denote the morphism $X\to \P^1_\Q$ by $\pi$. 
Let $k_i$ be the extension of $\Q$ of degree at most 2
given by the class $\delta_i(\m)$, for $i=1,\ldots,n$.

See \cite[\S 11.1]{CTS21} for the definition and basic properties of
the vertical Brauer group  $\Br_{\rm vert}(X)=\Br_{\rm vert}(X/\P^1_{\Q})$ 
of the morphism $\pi\colon X\to\P^1_\Q$.
In the assumptions of Theorem \ref{f}, 
Condition (D) implies that $\Br(X)[2^\infty]\subset\Br_{\rm vert}(X)$
provided $\delta_i(\m)\neq 1\in {\Q}^\times/{\Q}^{\times 2}$ for some $i$, see \cite[p.~648]{CSS98}.
Every element of $\Br_{\rm vert}(X)$ can be written as
$\sum_{i\in I}(k_i/\Q, t-e_i)+\alpha$, where $\alpha\in\Br({\Q})$ and $I$ is a subset of $\{1,\ldots,n\}$
such that $\prod_{i\in I}\delta_i(\m)=1\in {\Q}^\times/{\Q}^{\times 2}$.

\subsection{Preparation for the proof}\label{reminders}

In this section we recall some auxiliary constructions used in the proof of the main result of \cite{CSS98}. We refer to \cite[\S 1]{CSS98} for more details.

For any place $v$ of $\Q$, the $\F_2$-vector space 
$\fH(\Q_v)= (\Q_{v}^\times/\Q_{v}^{\times 2})^2$ 
has a non-degenerate alternating bilinear form
given by  $$e_v((x,y),(x',y'))=\inv_v(x,y')+ \inv_v(x',y) \in \Z/2.$$

Let $S$ be a finite set of places of $\Q$ containing $2$ and the real place $\infty$.

Let $V_{S}=\oplus_{v\in S} \fH(\Q_v)$. We equip $V_S$ with the orthogonal 
direct sum $e_S$ of bilinear forms $e_v$ for $v\in S$.
Let $I^{S}$ be the image of the natural map
$\fH(\Z_{S})\to V_{S}$. (This map is injective by \cite[Proposition 1.1.1]{CSS98}.)
Then $I^{S}$ is a maximal isotropic subspace of $V_{S}$.
By \cite[Proposition 1.1.2]{CSS98} we can choose maximal isotropic subspaces $K_v$ in 
$\fH(\Q_v)$ for $v\in S$ such that $K_p=\fH(\Z_p)$ when $p$ is an odd prime and 
we have $V_S=I^S\oplus K_S$, where $K_S = \oplus_{v\in S} K_{v}$. 
Let $t_{S} \colon V_{S} \to I^S$ be the projection along $K_{S}$.

Let $E$ be an elliptic curve over $\Q$ with $E(\Q)[2] \simeq (\Z/2)^2$.
For each place $v$ of $\Q$, let $W_v:=\partial(E(\Q_{v}))\subset \fH(\Q_{v})$
be the image of $E(\Q_{v})$ under the Kummer map.
By local Tate duality, $W_v$ is a maximal isotropic subspace of  $\fH(\Q_{v})$. Moreover,
for an odd prime $p$ where $E$ has good reduction we have $W_{v}=\fH(\Z_{p})$, see
\cite[Chapter 4, \S 3, Lemma 3.5]{MilneEll}.
Then $W_{S}:= \oplus_{v\in S} W_{v}$ is a maximal isotropic space of $V_{S}$.
Let us define ${\bf I}^S=  {\bf I}^S(E)$ as
$${\bf I}^S:=  I^S \cap (W_{S} +K_{S}) \subset V_{S}.$$
Finally, we define ${\bf W}_{S}={\bf W}_{S}(E)$ by
$${\bf W}_{S}= W_{S}/(W_{S}\cap K_{S})=\oplus_{v\in S}\big(W_{v}/(W_{v}\cap K_{v})\big).$$
We refer to \cite[Proposition 1.2.3]{CSS98} for the proofs of the following results.

\smallskip

\noindent (1) The projection $t_{S}\colon V_{S} \to I^S$ induces an isomorphism  
$\tau_S\colon{\bf W}_{S} \stackrel{\sim}\lra {\bf I}^S.$ 

\smallskip

\noindent (2) The pairing $e_S\colon V_{S} \times V_{S}  \to \Z/2$ restricts to
a pairing $I^S \times W_{S} \to\Z/2$, which induces a pairing
${\bf e}_{S} \colon {\bf I}^S \times {\bf W}_{S} \to\Z/2$.
Then $B(x,y):={\bf e}_{S}(x,\tau_S^{-1}(y))$ is a symmetric bilinear form
$$B \colon {\bf I}^S \times {\bf I}^S \to \Z/2.$$

\noindent (3) If $S$ contains all places of bad reduction of the elliptic curve $E$, then the
kernel of the symmetric bilinear form $B(x,y)$ is isomorphic to
the 2-Selmer group $\Sel_2(E)$.

\subsection{Everywhere locally soluble fibres}\label{fibreslocallysolvable}

Let $(Q_v)\in X({\bf A}_\Q)^{\Br_{\rm vert}(X)}$.
After an automorphism of $\P^1_{\Q}$, we may assume
that each point $Q_{v}$ lies in a smooth fibre of $\pi$ which is not the fibre at infinity.
We may also assume that $Q_{\infty}$ is contained in the open subset of $U(\R) \subset \A^1(\R)$
given by $t>\max\{e_1,\ldots,e_n\}$, and that the restriction of the projection $X(\R) \to \P^1(\R)$ 
to this open set has an analytic section.
For this  standard procedure, which uses the   finiteness
of $\Br_{\rm vert}(X)/\Br(\Q)$, we refer to \cite[pp.~595--596]{CSS98}.

We choose a finite set of `bad' places $S_0$ as in \cite[p.~596]{CSS98}.
In particular, $S_0$ contains the real place and the prime 2,
the quadratic field extensions $k_{i}/\Q$
are unramified outside $S_0$, the  elements $e_i \in \Q$ are integers outside $S_0$,
the differences $e_i-e_j$ are units outside $S_0$ for $i\neq j$.
We require that $c_{i}(t)\in\Z_{S_{0}}[t]$ and the leading coefficient of each
difference $c_i(t)-c_j(t)$ is in $\Z_{S_{0}}^{\times}$. The last condition implies that
the fibre at infinity of $E\to\P^1_\Q$ has good reduction outside of $S_0$.

We have $X=X(\m)$, where $\m=(m_1(t),m_2(t))$. Each $m_i(t)$ is a product of
the leading coefficient $\rho_i\in\Q^\times$ and some of the polynomials $t-e_j$.
We require that $\rho_1,\rho_2\in\Z_{S_{0}}^{\times}$.  This condition implies that
the fibre at infinity of $X\to\P^1_\Q$ has good reduction outside of $S_0$.

Let $X_U=\pi^{-1}(U)$. 
One of the assumptions of Theorem \ref{f} is $X({\bf A}_\Q)^{\Br_{\rm vert}}\neq\emptyset$.
By Harari's formal lemma \cite[Theorem 13.4.3]{CTS21}
 applied to $(k_{i}/\Q, t-e_{i})\in\Br(X_U)$ for $i=1,\ldots,n$,
there is a finite set of places $S_{1}$ containing $S_0$ and points $t_p\in U(\Q_p)$
for $p\in S_{1 }\setminus S_0$ with $X_{t_p}(\Q_p)\neq\emptyset$
such that
\begin{equation} 
\sum_{p\in S_{1}}\inv_p(k_i/\Q,t_p-e_i)=0, \ \ \ \text{for} \ \ \ i=1,\ldots,n.\label{one}
\end{equation}
Here we do not include the real term $\inv_\R(k_i/\Q,t_{\infty}-e_i)$, 
which is zero when $t_{\infty} >e_{i}$.

\medskip

Our goal is to find $t=\lambda/\mu $ with $\lambda, \mu\in\Q$, $\mu\neq 0$,
such that $X_{t}(\Q) \neq \emptyset$.
We  start by  imposing local conditions on the pair  $(\lambda,\mu) \in (\Q)^2$ at finitely many places. 

\smallskip

{\bf (a)} {\it At a prime $p\in S_{1}$ we require that $\lambda$ is close
to $t_{p}$ as in $(\ref{one})$ and $\mu$ is close to $1$ in the topology of $\Q_p$.} 
In particular, $\mu \in \Q_{p}^{\times 2}$.

\smallskip

{\bf (b)} {\it At the real place we require that $\lambda>C\mu>0$, where 
$C>\max\{0,e_1,\ldots,e_n\}$.}

\smallskip

We choose distinct primes $q_1$ and $q_2$ not in $S_{1}$ such that
\smallskip

{\em every element of $\Z_{S_1}^\times$ is a square at both $q_1$ and $q_2$;}

{\em $q_1$ and $q_2$ are squares in $\Q_p$, for $p\in S_{1}$;}

{\em $q_1$ is a square in $\Q_{q_2}$ and $q_2$ is a square in $\Q_{q_1}$.}

\smallskip

\noindent Indeed, it is enough to take $q_1$ split in the multiquadratic extension of $\Q$ given by adjoining 
the square roots of $-1$ and the primes in $S_1$.
  Then choose $q_2$ with the same property and also
a square at $q_1$. Note that $q_1\equiv q_2\equiv 1  \ {\rm mod}  \ 8$.
The remaining properties follow from quadratic reciprocity.

Choose two elements in $\{e_1,\ldots,e_n\}$ on which the function ${\bf v}$ takes different 
values.
Without loss of generality we can assume that they are $e_1$ and $e_2$.
The local conditions on $(\lambda,\mu)$ at $q_1, q_2$ are as follows. 
\smallskip

{\bf (c)} {\it For $i=1,2$ we require that $\mu$ is a  non-square unit at $q_i$ and
$\val_{q_i}(\lambda-e_i\mu)=1$.}
This implies  $\val_{q_i}(\lambda-e_j\mu)=0$ when $i\neq j$.
 
\smallskip

For each $i=1, \dots, n$, we  let $T_{i}$ be a finite set of primes which split in the extension 
$k_{i}/\Q$ and in the field $\Q(\sqrt{q_{1}}, \sqrt{q_{2}})$ such that
$T_i\cap (S_{1 }\cup\{q_1,q_2\})=\emptyset$ and  $T_i\cap T_j=\emptyset$ for 
$i\neq j$.
\smallskip

{\bf (d)} {\it At a prime $p\in T_i$ we require that $\val_p(\lambda-e_i\mu)=1$
and $\mu$ is close to $1$ in the topology of $\Q_p$.}

\smallskip

Let $T=S_{1}\cup\{q_1,q_2\}\cup(\cup_{i=1}^n T_i)$. 
Theorem \ref{HSW} implies the existence of pairs
 $(\lambda,\mu) \in (\Z_T)^2$ 
satisfying all local conditions (a), (b), (c), (d) at the places of $T$ and such that for each $i=1,\ldots,n$ we have 
\begin{equation}\label{additivecomb}
\lambda-e_i\mu=p_i u_i,
\end{equation}
where $p_i$ is a prime not in $T$ such that $p_i\neq p_j$ for $i\neq j$, and $u_i\in\Z_T^\times$.

\brem{\rm For any prime $p\notin S_{1}$,  if $v_{p}(\mu)>0$ then 
$v_{p}(\lambda -e_{i}\mu)=0$ for each $i=1, \dots, n$.
Indeed, by (c) and (d) we have $v_{p}(\mu)=0$ for $p \in \{q_1,q_2\}\cup(\cup_{i=1}^n T_i)$,
so $p\notin T$. Then $p$ must be one of the primes $p_1,\ldots,p_n$, say $p=p_i$. But
$v_{p_i}(\mu)>0$ and
$v_{p_i}(\lambda -e_{i}\mu)>0$ imply $v_{p_{i}}(\lambda)>0$, hence
$v_{p_{i}}(\lambda-e_{j}\mu)>0$ for all $j=1, \dots, n$, which is a contradiction since
$v_{p_{i}}(\lambda-e_{j}\mu)=0$ for $i\neq j$.}
\erem

The following proposition is the analogue of \cite[Proposition 2.1.3 (i)]{CSS98}.

\bpr \label{pro}
Let $T=S_{1}\cup\{q_1,q_2\}\cup(\cup_{i=1}^n T_i)$ be a set of places of $\Q$ as above.
For $(\lambda,\mu) \in (\Z_{T})^2$ as in $(\ref{additivecomb})$
we have $X_{\lambda/\mu}({\bf A}_{\Q})\neq\emptyset$.
For any place $v$ the image of $\m(\lambda/\mu)$ in $\fH(\Q_v)$ belongs to 
$W_v(E_{\lambda/\mu})$. 
\epr
{\em Proof.} By (\ref{one}) and local conditions (a)
(in particular, $\mu \in \Q_{p}^{\times 2}$ for $p\in S_1$)
we have
$$\sum_{v\in S_{1}}\inv_v(k_i/\Q,\lambda-e_i\mu)=0.$$
Global reciprocity gives
\begin{equation}
\sum_{v\notin S_{1}}\inv_v(k_i/\Q,\lambda-e_i\mu)=0. \label{TWO}
\end{equation}
We have $\inv_v(k_i/\Q,\lambda-e_i\mu)=0$ when $v\in T_i$ or $v=q_i$, 
because in this case $v$ splits in $k_i$.
Suppose $i\neq j$. Let $v \in T_{j}$. If we had $v(\lambda-e_{i}\mu)>0$
then we would have $v ((e_{i}-e_{j}) \mu) >0$, hence $v(\mu)>0$ since $v \notin S_{0}$.
But this is impossible since $\mu$ is close to 1 in $\Q_{v}$. Thus 
$v(\lambda-e_{i}\mu)= 0$. Since $k_i/\Q$ is unramified at $v\notin S_{0}$ we obtain
 $\inv_v(k_i/\Q,\lambda-e_i\mu)=0$. If $v$ is not in $T\cup\{p_i\}$ then $v(\lambda-e_{i}\mu)=0$
and $k_{i}/\Q$ is unramified at $v \notin S_{0}$. Thus  $\inv_v(k_i/\Q,\lambda-e_i\mu)=0$.
From  (\ref{TWO}) we obtain $$\inv_{p_i}(k_i/\Q,p_iu_i)=0.$$
Since $u_{i}$ is a unit at $p_{i}$
and $k_{i}/\Q$ is unramified outside of $S_{0}$,
this implies that $p_i$ splits in $k_i$.

Let us prove that $X_{\lambda/\mu}$ is everywhere locally soluble.
This is true for the places in $S_1$ by approximation, in view of
conditions (a) and (b). Modulo $q_i$, for $i=1,2$,
the reduction of $\lambda/\mu$ is the same as the reduction of $e_i$, by condition (c).
Since $q_1$ and $q_2$ split in every $k_i$, we have $X_{\lambda/\mu}(\Q_{q_i})\neq\emptyset$.
The same argument applies to the primes in $T_i$, by condition (d), and to the primes $p_i$,
by (\ref{additivecomb}). If $p$ is a prime outside of $T\cup\{p_1,\ldots,p_n\}$, then 
(\ref{additivecomb}) implies that $X_{\lambda/\mu}$ has good reduction at $p$, hence
$X_{\lambda/\mu}(\Q_p)\neq\emptyset$.
(This also applies to the primes $p \notin S_{1}$ such that $v_p(\mu)>0$, because the fibre at infinity
of $X\to\P^1_\Q$ has good reduction outside of $S_1$.)
Thus $X_{\lambda/\mu}$ is everywhere locally soluble, and this implies the last statement of the proposition. 
\hfill $\Box$

\subsection{Zariski density of rational points}
 
Let us explain the strategy of the proof.
We keep the notation of Section \ref{reminders}. 
Recall that $X=X(\m)$, where $\m=(m_1(t),m_2(t))\in\fS_0\subset\fH(\Q[U])$.
We fix the sets of places $S_1$ and $\{q_1,q_2\}$, and consider the variable sets of places $T_i$
as above. For $T=S_{1}\cup\{q_1,q_2\}\cup(\cup_{i=1}^n T_i)$, by
Theorem \ref{HSW}, there exist $(\lambda,\mu)\in(\Z_T)^2$
satisfying (a), (b), (c), (d), and (\ref{additivecomb}).
Let $S$ be the union of $T$ and $\{p_{1}, \dots, p_{n}\}$. Thus we have
$$S=S_{1}\cup\{q_1,q_2\}\cup(\cup_{i=1}^n T_i)\cup\{p_{1}, \dots, p_{n}\}.$$
The elliptic curve $E_{\lambda/\mu}$ has good reduction outside of $S$. 

We let ${\bf I}^S= {\bf I}^S(E_{\lambda/\mu})$.
The inclusion $\fH(\Z_{S_{1}}) \subset \fH(\Z_{S})$ identifies $I^{S_{1}}$ with
a subspace of $I^{S}$. Let  $x\in {\bf I}^{S_{1}}$. 
By definition, for $p\in S_1$, the $p$-component of $x$ is contained in $W_{S_{1}}+ K_{S_{1}}$. 
For $p \in S \setminus S_{1}$, the $p$-component of $x$
is a unit, hence is contained in $\fH(\Z_{p})= K_{p}$.
Thus ${\bf I}^{S_{1}} \subset {\bf I}^{S}$. More precisely, under the isomorphism
 $$\tau_{S} : {\bf W}_{S} = \oplus_{v\in S} W_{v}/(W_{v}\cap K_{v}) \stackrel{\sim}\lra {\bf I}^S,$$
 the summand ${\bf W}_{S_{1}}$ maps exactly to the naturally embedded ${\bf I}^{S_{1}}$.

By Proposition \ref{pro}, the fibre $X_{\lambda/\mu}$ is everywhere locally soluble, hence 
$\m(\lambda/\mu)$ is contained in $\Sel_2(E_{\lambda/\mu})\subset \fH(\Q)$. 
The choice of $S_1$ and (\ref{additivecomb}) imply that
$\m(\lambda/\mu)\in\fH(\Z_S)$, thus the image of $\m(\lambda/\mu)$
in $I^S\subset V_S$ is contained in the kernel of the symmetric bilinear form
$B(x,y)$ on ${\bf I}^S=I^S \cap (W_{S}+K_{S})$, this kernel being
naturally isomorphic to $\Sel_2(E_{\lambda/\mu})$ as recalled in Section \ref{reminders}.
Our goal is to show that subject to the hypotheses of the theorem 
we can choose the sets of primes $T_i$ so that this kernel is an $\F_2$-vector space of dimension 3,
for any $(\lambda,\mu)\in(\Z_S)^2$ satisfying (a), (b), (c), (d), and (\ref{additivecomb}).
This will allow us to apply Corollary \ref{maincor} (ii) to conclude that 
$X_{\lambda/\mu}(\Q)\neq\emptyset$ and that the rank of $E_{\lambda/\mu}$~is~1.

\medskip

To control the pairing $B(x,y)$  we represent ${\bf I}^{S}$ as a direct sum of subspaces.

Let $i\in\{1,\ldots,n\}$. Since $V_{S_{1}}=I^{S_{1}}\oplus K_{S_{1}}$, 
there is a unique element $c_i\in \fH(\Z_{S_1})$ such that the image $a_i$ of 
$c_i (\lambda-e_i\mu)^{\v(e_{i})} \in  \fH(\Z_S) $ in $V_S$
has its $v$-component in $K_v$ for $v\in S_{1}$. 
 In view of the local conditions (a), (b) on $(\lambda,\mu)$ at the places of $S_{1}$,
{\em
 the elements $c_1,\ldots,c_n$ do not depend on the choice of $(\lambda,\mu)$
in} (\ref{additivecomb}).
The valuation vector of $a_i$ at the primes outside $S_{1}$ is contained in 
$\langle \v(e_i)\rangle \subset(\Z/2)^2$.
Comparing with the valuation vectors of the images of the 2-torsion points 
under the Kummer map (\ref{2-torsion}) at the primes $p\in S\setminus S_1$, we check 
that $a_i\in {\bf I}^{S}$, for $i=1,\ldots,n$. Let $A\subset {\bf I}^{S}$ be the span of $a_1,\ldots,a_n$.

For $i=1,2$, let $u_i$ be the image of $q_i^{\v(e_i)}$ in $I^S$. 
The image of $u_i$ in $V_v$ is trivial for $v\in S_1$ by the choice of $q_i$.
For $p\notin S_1$, $p\neq q_i$, this image is contained in $K_p$.
By comparing with the images of the points of $E(\Q_{q_i})[2]$, we check that
the image of $u_i$ in $V_{q_i}$ is contained in $W_{q_i}$.
Thus  $u_i \in {\bf I}^S$.
Call $U \subset {\bf I}^{S}$ the linear span of $u_{1}$ and $u_{2}$.

Let $B_3=\tau_{S}(\oplus_{i=1}^n \oplus_{v\in T_i}W_v/(W_v\cap K_v)) \subset {\bf I}^S$.

At each prime $p \in \{p_{i}\} \cup T_{i}$ and also at $q_{i}$ for $i=1,2$, 
valuation induces an isomorphism
$W_p/(W_p\cap K_p)\simeq\langle {\bf v}(e_i)\rangle$.
Under the isomorphism $\tau_S\colon{\bf  W}_S \stackrel{\sim}\lra {\mathbf I}^S$, 
the local summands of ${\bf  W}_S$ supported at \(S_1\), at \(q_1,q_2\),
 and at the primes of the sets \(T_i\) correspond respectively to
\(\mathbf I^{S_1}\), \(U\), and \(B_3\). 
By the choice of \(c_i\), the \(S_1\)-component of \(\tau_S^{-1}(a_i)\) is zero. 
Moreover, the projection of  
$\tau_S^{-1}(a_i)$ onto $W_{p_{j}}/(W_{p_{j}}\cap K_{p_{j}})$
is zero for \(j\ne i\) and is non-zero for \(j=i\). Hence \(A\) projects isomorphically onto
 $\bigoplus_{i=1}^n W_{p_{i}}/(W_{p_{i}}\cap K_{p_{i}})$.
 We thus have the direct sum decomposition
$$\mathbf I^S= {\bf I}^{S_{1}} \oplus A\oplus U\oplus B_3.$$
Let $U^\perp$ be the orthogonal complement to $U$ in $\mathbf I^S$ with respect to 
the symmetric bilinear form $B$.
Let $\gamma\colon {\bf I}^{S} \to (\Z/2)^2$ be the sum of the valuation vectors at
the primes $p_1,\ldots,p_n$. This is a surjective map such that 
$\gamma(a_i)=\v(e_i)$ and 
$$\gamma({\bf I}^{S_{1}})=\gamma(U)=\gamma(B_3)=0.$$
Let $\omega$ be the non-degenerate alternating bilinear form on $(\Z/2)^2$ given by 
$$\omega\big((x,y),(x',y')\big)=xy'+yx'.$$

\ble \label{3.6}
For any $x\in  {\bf I}^{S}$ we have $B(x,u_i)=\omega(\gamma(x),\v(e_i))$, for $i=1,2$. 
Thus $U\subset U^\perp=\Ker(\gamma)$. The kernel
of the bilinear  form on $U^\perp/U$ induced by $B$ is naturally isomorphic to the kernel 
of $B$ on ${\bf I}^{S}$.
\ele
{\em Proof.} From the definition of $u_i$ we obtain that $\tau_S^{-1}(u_i)$ is supported in
$${\bf W}_{q_i}=W_{q_i}/\big(W_{q_i}\cap K_{q_i}\big)\cong\Z/2\subset(\Z/2)^2,$$ 
where the second isomorphism (given by the valuation) sends $\tau_S^{-1}(u_i)$ to $\v(e_i)$.
Thus $B(x,u_i)=\omega(\gamma(x),\v(e_i))=0$ when $x\in{\bf I}^{S_1}$
because the elements of $\Z_{S_1}^\times$ are squares at $q_i$, by the choice of $q_i$.
The same applies to $x\in B_3$ and to $x=u_j$, $i\neq j$.

Let us compute $B(u_i,u_i)$ and $B(a_i,u_i)$. Both values vanish, by
the following observation: for any $\alpha,\beta\in\Q_p^\times/\Q_p^{\times 2}$
and $\v\in(\Z/2)^2$ we have $e_p(\alpha^\v,\beta^\v)=0$. 
Note that this proves that $U\subset U^\perp$.

We have $\gamma(u_i)=0$
and $\gamma(a_i)=\v(e_i)$, so in both cases we have $\omega(\gamma(x),\v(e_i))=0$.

Next, suppose that $j\neq i$. We have 
$$B(a_j,u_i)=e_{q_i}(\mu^{\v(e_j)}(\lambda/\mu-e_j)^{\v(e_j)},\tau_S^{-1}(u_i)).$$
By condition (c), the reduction of $\lambda/\mu$ modulo $q_i$ is $e_i$. By our choice of $S_1$
we have $e_i-e_j\in\Z_{S_1}^\times$, so this is a square at $q_i$, by our choice of $q_i$.
Thus we have
$$B(a_j,u_i)=e_{q_i}(\mu^{\v(e_j)},\tau_S^{-1}(u_i)).$$
Since $\mu$ is a non-square unit at $q_i$ by condition (c), this equals 
$\omega(\v(e_j),\v(e_i))\in\Z/2$.
On the other hand, we have $\gamma(a_j)=\v(e_j)$, so $\omega(\gamma(a_j),\v(e_i))$
gives the same value.

\medskip

We need the following lemma from linear algebra.

\ble\label{linear}
Let  $V$ be a finite dimensional vector space over a field $k$. Let
$B$ be a symmetric bilinear form on $V$ with kernel $\Ker(B)\subset V$.
Let $U \subset V$ be a totally isotropic subspace such that $U\cap \Ker(B)=0$.
Let $\overline{B}$ be the symmetric bilinear form on $U^{\perp}/U$ induced by $B$.
Then the natural map $U^{\perp} \to U^{\perp}/U$ induces an isomorphism 
 $\Ker(B) \stackrel{\sim}\lra  \Ker(\ov{B})$. \hfill $\Box$
\ele
 
It remains to prove the last statement of Lemma \ref{3.6}. 
We already proved that $U\subset U^\perp$. 
Since $\gamma$ is surjective, the formula $B(x,u_i)=\omega(\gamma(x),\v(e_i))$ implies that
$U \cap \Ker(B)=0$. It remains to apply Lemma \ref{linear}.  \hfill $\Box$

\medskip

Define $$\eta(\lambda,\mu)=\sum_{p\notin S, \  \val_p(\mu)>0}\inv_p(\lambda,\mu) \in \Z/2,$$
where the local invariant $\inv_p$ takes values in $\Z/2$. 

We shall use the term `fixed' as a shorthand for 
`not depending on the choice of the sets $T_i$ and the pair $(\lambda,\mu)$ satisfying
local conditions (a), (b), (c), (d), and~(\ref{additivecomb})'.

The following statement is the analogue of \cite[Proposition 2.4.2]{CSS98}.

\bpr
There is a fixed symmetric bilinear form $B^*(x,y)$ on ${\bf I}^{S_{1}} \oplus A$
such that the restriction of $B(x,y)$ to ${\bf I}^{S_{1}} \oplus A$ is
$$B^*(x,y)+\eta(\lambda,\mu) \omega(\gamma(x),\gamma(y)).$$
In particular, the restriction of $B(x,y)$ to ${\bf I}^{S_1}\oplus (A\cap\Ker(\gamma))$ 
is fixed.
\epr
{\em Proof.} 
We note that the restrictions of $B(x,y)$ to ${\bf I}^{S_{1}}\times {\bf I}^{S_{1}}$
and ${\bf I}^{S_{1}}\times A$ are fixed. (This uses the arguments of \cite[p.~609]{CSS98}).

Let $R_i$ be the set of primes $p\notin S_1$ such that $v_p(\lambda-e_i\mu)>0$.
Thus $R_i=\{p_i\}\cup T_i$ for $i\geq 3$ and $R_i=\{p_i,q_i\}\cup T_i$ for $i=1,2$.

Let $i$ and $j$ be distinct elements of $\{1,\ldots,n\}$. 
Since $\tau_S^{-1}(a_j)$ has zero $p$-components for $p\notin R_j$, and for $p\in R_j$ 
the $p$-component of $a_i$ is in $\fH(\Z_p)$, we have 
$$B(a_i,a_j)=\sum_{p\in R_j} e_p(a_i,a_j).$$
From the definition of the pairings $e_p$ we obtain
\begin{equation}
B(a_i,a_j)=\omega(\v(e_i),\v(e_j))\sum_{p\in R_j} \inv_p(\lambda-e_i\mu,\lambda-e_j\mu)+
\sum_{p\in R_j} \inv_p(C,\lambda-e_j\mu). \label{B}
\end{equation}
Here $C$ is one of the two coordinates of $c_i$ or their product (depending on $\v(e_j)$),
thus $C$ is a fixed element of $\Z_{S_1}^\times$. Since $\lambda-e_j\mu$ is a unit outside
of $S_1\cup R_j$, global reciprocity implies that the second sum in (\ref{B}) equals
$$\sum_{p\in S_1} \inv_p(C,\lambda-e_j\mu),$$
which is fixed. Now we turn to the first sum in (\ref{B}). If $p\in R_j$, then $p$ is odd,
$\mu$ is a unit at $p$, and $v_p(\lambda-e_j\mu)=1$. 
Since $\lambda-e_i\mu\equiv (e_j-e_i)\mu\bmod p$, we rewrite the first sum in (\ref{B}) as
\begin{eqnarray}
&\sum_{p\in R_j}\inv_p(\mu,\lambda-e_j\mu)+\sum_{p\in R_j}\inv_p(e_j-e_i,\lambda-e_j\mu)\\
=&\sum_{v\notin R_j}\inv_v(\mu,\lambda-e_j\mu)+\sum_{v\notin R_j}\inv_v(e_j-e_i,\lambda-e_j\mu).\label{S}
\end{eqnarray}
The second sum in (\ref{S}) is fixed since $e_j-e_i\in\Z_{S_1}^\times$ is fixed.
The first sum in (\ref{S}) has zero summands for $v\in S_1$ because $\mu$ is a square 
in $\Q_v$, so this sum is actually only over the primes $p\notin S_1$ such that $v_p(\mu)>0$.
Then $\lambda-e_j\mu\equiv \lambda\bmod p$, so the first sum in (\ref{S}) equals
$\eta(\lambda,\mu)$. This finishes the proof for $B(a_i,a_j)$ for $i\neq j$.

Let us now show that $B(a_i,a_i)$ is fixed. Let $\tau^{(i)}$ be one of the classes (\ref{2-torsion})
whose mod 2 valuation at $t-e_i$ is $\v(e_i)$. We can write
$\tau^{(i)}=d_i\prod_{j\in N} (t-e_j)^{\v(e_j)}$, where $d_i\in\fH(\Z_{S_1})$, and 
$N$ is a subset of
$\{1,\ldots,n\}$ containing $i$. The degree of each of the three differences $c_r(t)-c_s(t)$ is even,
hence $\sum_{j\in N}\v(e_j)=0\in (\Z/2)^2$. From the definition of $a_j$ we thus obtain
that the class of $\tau^{(i)}(\lambda/\mu)$ modulo squares maps to an element of $V_S$
which is the sum of a fixed element $d'_i\in V_{S_1}$ and $\sum_{j\in N} a_j$.
We have $\tau^{(i)}(\lambda/\mu)\in\Sel_2(E_{\lambda/\mu})$, so this element is in the kernel of
$B(x,y)$. Thus 
$$B(a_i,d'_i)+B(a_i,a_i)+\sum_{j\in N\setminus\{i\}} B(a_i,a_j)=0,$$
where the first summand is fixed. It is enough to prove that the third term here is fixed.
Using the already proved statement about $B(a_i,a_j)$ for $i\neq j$, together with
$\sum_{j\in N}\v(e_j)=0$, we see that the
contribution of $\eta(\lambda,\mu)$ equals
$$\sum_{j\in N\setminus\{i\}}\omega(\v(e_i),\v(e_j))=\omega(\v(e_i),\v(e_i))=0.$$ 
This finishes the proof. \hfill $\Box$

\medskip

Recall that $a_i$ is the image of $c_i (\lambda-e_i\mu)^{\v(e_{i})}\in\fH(\Z_S)$ in $I^S$;
moreover, $a_i\in {\bf I}^S$ for $i=1,\ldots,n$.
Sending $a_i$ to $c_i(t-e_i)^{\v(e_i)}$, for $i=1,\ldots,n$, defines an isomorphism
$A\stackrel{\sim}\lra(\Z/2)^n\subset \fS$. 
Its composition with $\val_\infty\colon \fS\to(\Z/2)^2$ coincides with the restriction of
$\gamma$ to $A$, cf.~(\ref{gamma}). 
Define $A_0:=A\cap\Ker(\gamma)$. Hence $A\stackrel{\sim}\lra(\Z/2)^n\subset \fS$
restricts to an isomorphism $\phi\colon A_0\stackrel{\sim}\lra(\Z/2)^{n-2}\subset\fS_0$. 
Let us extend $\phi$ to an injective homomorphism
$$\phi\colon{\bf I}^{S_1} \oplus A_0\to \fH(\Z_{S_1})\oplus (\Z/2)^{n-2}\subset\fS_0,$$
by defining $\phi$ on ${\bf I}^{S_1}$ to be the restriction to ${\bf I}^{S_1}\subset I^{S_1}$
of the inverse of the natural isomorphism
$\fH(\Z_{S_1})\stackrel{\sim}\lra I^{S_1}$. 
By the definition of the $a_i$, the composition
$${\bf I}^{S_1}\oplus A_0\stackrel{\phi}\lra \fH(\Z_{S_1})\oplus (\Z/2)^{n-2}
\stackrel{\rm ev}\lra \fH(\Z_S)\stackrel{\sim}\lra I^S,$$
where ${\rm ev}$ is the evaluation at $t=\lambda/\mu$, is the natural inclusion
${\bf I}^{S_1}\oplus A_0\hookrightarrow{\bf I}^S\hookrightarrow I^S$.

By the choice of $S_0$, the leading coefficients of $m_1(t)$ and $m_2(t)$ are units 
outside of $S_0\subset S_1$, hence $\m\in  \fH(\Z_{S_1})\oplus (\Z/2)^{n-2}$.
Since $X_{\lambda/\mu}$ is everywhere locally soluble by Proposition \ref{pro}, 
the image of $\m(\lambda/\mu)\in\fH(\Z_S)$ in $I^S$ belongs to 
$\Ker(B)\subset {\bf I}^S\subset I^S$.
Comparing the valuations at the primes in $S\setminus S_1$, we see that this image is
contained in ${\bf I}^{S_1}\oplus A_0$. Thus $\m\in \phi({\bf I}^{S_1}\oplus A_0)$.

Similar arguments show that $\partial(E(\Q(t))[2])\subset\fH(\Z_{S_1})\oplus (\Z/2)^{n-2}$. Moreover, the image of $\partial(E(\Q(t))[2])$
in $I^S$ belongs to $\Ker(B)\subset {\bf I}^S\subset I^S$, so $\partial(E(\Q(t))[2])$
is also contained in $\phi({\bf I}^{S_1}\oplus A_0)$.
Define
$$B_0:=\phi^{-1}\big(\F_2\m+\partial(E(\Q(t))[2])\big)\subset {\bf I}^{S_{1}}\oplus A_0.$$
By the above, we have $B_0\subset\Ker(B)$. Choose subgroups $B_1$ and $B_2$ in 
${\bf I}^{S_{1}}\oplus A_0$ such that 
$B_0\oplus B_1$ is the kernel of the restriction of $B$ to ${\bf I}^{S_1} \oplus A_0$, and we have
$${\bf I}^{S_{1}}\oplus A_0=B_0\oplus B_1\oplus B_2.$$

By Condition (D) in the theorem, for each non-zero $z\in B_1$ there is an $i\in\{1,\ldots,n\}$
such that $\delta_i(\phi(z))\in \Q^\times/\Q^{\times 2}$ does not belong to the subgroup
$\langle \delta_i(\m)\rangle$. Then by \cite[Lemma 2.5.2]{CSS98} 
we can choose a prime $p\notin S_1\cup\{q_1,q_2\}$
that splits in $k_i$ and such that $e_p(\phi(z)(x_p),r_p)\neq 0$, 
for any $x_p\in\Q_p$ that meets $e_i$ transversally at $p$, and some 
$r_p\in \partial(E_{x_p}(\Q_p))\subset\fH(\Q_p)$.
Using that $q_1,q_2\notin S_1$ we can arrange that $p$ also splits in $\Q(\sqrt{q_1},\sqrt{q_2})$.
We choose $\dim_{\F_2} (B_1)$ such primes $p$ so that the pairings above give the dual space of $B_1$.
The set $T_i$ consists of the primes $p$ attached to the vectors of a basis of $B_1$
with the same value of $i$. This gives the set of primes $\cup_{i=1}^n T_i$. 

Recall that $B_3=\tau_{S}(\oplus_{i=1}^n \oplus_{v\in T_i}W_v/(W_v\cap K_v)) \subset {\bf I}^S$.
By Lemma \ref{3.6} we have $B_3\subset U^\perp$
since $\gamma(B_3)=0$. Write $\ov B_3$ for the image
of $B_3$ in $U^\perp/U$. Using that $\mu$ is close to 1 at the primes of $\cup_{i=1}^n T_i$,
we obtain that $B$ induces a perfect pairing $B_1\times\ov B_3\to\Z/2$.

Applying \cite[Lemma 2.5.3]{CSS98} to $B_1\oplus B_2$ and $\ov B_3$ we obtain that
the bilinear form induced by $B$ on  $B_1\oplus B_2\oplus\ov B_3$  is non-degenerate. 
Thus $\Ker(B)=B_{0}\simeq (\Z/2)^3$.  
Hence  $\Sel_2(E_{\lambda/\mu})\simeq\Ker(B)$  
is an $\F_2$-vector space of dimension 3.

 We conclude the proof as in \cite[p.~617]{CSS98}.
By Corollary \ref{maincor} (ii), $X_{\lambda/\mu}(\Q)\neq\emptyset$ and the rank of 
$E_{\lambda/\mu}$ is 1. In particular, $X_{\lambda/\mu}$ has a Zariski dense set of $\Q$-points. 
Increasing the positive constant $C$ in condition (b) produces infinitely many points 
$t\in\P^1_\Q(\Q)$ such that $X_t(\Q)$ is Zariski dense in $X_t$. Thus $X(\Q)$ is Zariski dense in $X$.
This finishes the proof of Theorem \ref{f}. \hfill $\Box$

\section{Quartic Del Pezzo surfaces over $\Q$}

\subsection{Intersections of two diagonal quadrics}

Let $k$ be a field of characteristic different from $2$ with separable closure $k^\s$.

A quartic del Pezzo surface $X$ over $k$ is a smooth intersection of two quadrics in $\P^4_k$. Thus $X$ is
the zero set of quadratic forms $\Phi_1$ and $\Phi_2$ in five variables. One calls 
$\det(\Phi_1-t\Phi_2)\in k[t]$ the {\em characteristic polynomial} of $X$. Without loss of generality
we assume that the characteristic polynomial has degree 5.

The proof of the following lemma is straightforward.

\ble \label{eins}
Let $X\subset\P^4_k$ be a quartic del Pezzo surface with a completely
split characteristic polynomial. Let $\Pi\cong\P^1_k$ be the pencil of
quadrics containing $X$, and let $L\subset\P^4_k$ be the projective plane through the vertices
of three of the singular quadrics in $\Pi$.
Consider the pencil of genus $1$ curves on $X$ cut out by the hyperplanes containing $L$.
The singular fibres of this pencil are $k$-rational if and only if $X$ can be given by
\begin{eqnarray}\begin{split}
&x_0^2+a_1x_1^2+a_2x_2^2+a_3x_3^2=0,\\ \label{X}
&x_4^2+a_1r_1^2x_1^2+a_2r_2^2x_2^2+a_3r_3^2x_3^2=0.
\end{split}
\end{eqnarray}
where $a_1,a_2,a_3\in k^\times$ and $r_1,r_2,r_3\in k^\times$, where $r_i\neq\pm r_j$ 
for $i\neq j$. \hfill$\Box$
\ele

The discriminants of the five rank 4 quadratic forms in $\Pi$ are the following elements of
$k^\times/k^{\times 2}$:
$$\e_0=\e_4=a_1a_2a_3, \quad \e_i=-a_ja_k(r_i^2-r_j^2)(r_i^2-r_k^2), \ \text{where}\ 
\{i,j,k\}=\{1,2,3\}.$$
The pencil of genus 1 curves on $X$ discussed in Lemma \ref{eins} is given by $x_4=tx_0$. 
Let $X'$ be the 
blowing-up of $X$ in the four geometric points of the base locus $x_0=x_4=0$ of this pencil. The projection to
$(x_0:x_4)$ defines a morphism $\pi\colon X'\to\P^1_k$ such that the fibre $X'_t$ is given by
\begin{equation}\begin{split}\label{X'}
&x_0^2+a_1x_1^2+a_2x_2^2+a_3x_3^2=0,\\
&t^2x_0^2+a_1r_1^2x_1^2+a_2r_2^2x_2^2+a_3r_3^2x_3^2=0.
\end{split}\end{equation}
The singular fibres of $\pi\colon X'\to\P^1_k$ are above the $k$-points $t=\pm r_i$, 
for $i=1,2,3$. Geometrically, each of them consists of two conics meeting transversally in two points.
The field of definition of each component of $X'_{\pm r_i}$ is $k(\sqrt{\e_i})$.

Let $K=k(t)$ and let $X'_ K$ be the generic fibre of $\pi$. Let $E$ be the Jacobian of $X'_K$. 
Let ${\mathcal A}=\pi^*{\mathcal B} \in \Br(k(X'))$ be the image of the sum of quaternion algebra classes
  $${\mathcal B}=\sum_{i=1}^3(\e_{i}, t-r_i) \in \Br(k(t))$$
under the natural map  $\pi^*\colon\Br(k(t)) \to \Br(k(X'))$.

Let $L$ be the purely transcendental extension $k(a_1,a_2,a_3,r_1,r_2,r_3)$ of $k$.
The following theorem shows that the Brauer group of the 
quartic del Pezzo surface over $L$ given by (\ref{X}) has a uniform generator.

\bthe \label{zwei}
Let $X\subset\P^4_k$ be a quartic del Pezzo surface given by $(\ref{X})$,
where $a_1a_2a_3r_1r_2r_3\neq 0$ and $r_i\neq\pm r_j$ for $i\neq j$.
Assume that $\e_0,\e_1,\e_2$ are linearly independent in $k^\times/k^{\times 2}$.
Then we have the following statements.

\smallskip

\noindent {\rm (i)} $\Pic(X)\cong\Z$;

\smallskip

\noindent {\rm (ii)} $\H^1(k,\Pic(X_{k^\s}))\cong\Z/2$;

\smallskip

\noindent {\rm (iii)} condition (D) holds for $\pi\colon X'\to\P^1_k$;

\smallskip

\noindent {\rm (iv)} the natural map $E(K)[2] \to E(K)/2$ is an isomorphism;

\smallskip

\noindent {\rm (v)} we have $\mathcal A\in\Br_\vert(X')=\Br(X')$; moreover, 
$\Br(X')/\Br_0(X')\cong\Z/2$ is generated by the image~of~$\mathcal A$.
\ethe
{\em Proof.} The proofs of (i) and (ii) are well-known.
For (i) see \cite[Proposition 2.3]{VAV14}.
For (ii) see \cite[Th\'eor\`eme 3.37]{Wit07}.

(iii) The morphism $\pi\colon X'\to\P^1_k$ is of the form considered in
Theorem \ref{f}. Using the same notation and working modulo squares, from
the formulae on \cite[p.~620]{CSS98} we obtain 
$$c_i-c_j=-\e_0(r_i^2-r_j^2)(t^2-r_k^2), \quad \{i,j,k\}=\{1,2,3\}.$$
The generic fibre $X'_K$ is a 2-covering of $E$ given by $(m_1,m_2)=(\e_1,\e_2)$.

Suppose that $\alpha=(\alpha_1,\alpha_2)$ is in the kernel of (\ref{map}). 
Write $\alpha_3=\alpha_1\alpha_2$.
The defining valuation conditions of $\fS$ imply that 
$$\alpha_i=z_i(t-r_j)^{x_j}(t+r_j)^{y_j}(t-r_k)^{x_k}(t+r_k)^{y_k},$$
with $z_1,z_2\in k^\times$, $z_3=z_1z_2$, $x_i,y_i\in\Z/2$, and $\{i,j,k\}=\{1,2,3\}$.
The condition $\alpha\in \fS_0$ implies that the degree in $t$ of each coordinate
is even, giving $x_1+y_1=x_2+y_2=x_3+y_3$. 
Using \cite[Lemma 2.2.1]{CSS98} we compute
$$\delta_{r_i}(\alpha)=z_i(r_i-r_j)^{x_j}(r_i+r_j)^{y_j}(r_i-r_k)^{x_k}(r_i+r_k)^{y_k}
\left(\e_0(r_i^2-r_j^2)(r_i^2-r_k^2)\right)^{x_i}.$$
The value of $\delta_{-r_i}(\alpha)$ is obtained by changing the signs of $r_i$ and replacing 
$x_i$ with $y_i$. We deduce that
$\delta_{r_i}(\alpha)\delta_{-r_i}(\alpha)=\e_0^{x_i+y_i}$. Since $\alpha$ is in the kernel of 
(\ref{map}),
we must have $\e_0^{x_i+y_i}\in\langle\e_i\rangle$.
Then the assumption of the independence of $\e_0,\e_1,\e_2$ implies $x_i=y_i$ for $i=1,2,3$.
Modulo the classes of 2-torsion points it remains to deal with
$$\alpha=(z_1(t^2-r_3^2),z_2(t^2-r_3^2)).$$
We have 
$$\delta_{r_1}(\alpha)=z_1(r_1^2-r_3^2), \quad \delta_{r_2}(\alpha)=z_2(r_2^2-r_3^2), \quad
\delta_{r_3}(\alpha)=z_1z_2\e_0(r_1^2-r_3^2)(r_2^2-r_3^2).$$
The product of the three terms is $\e_0$.
If $\alpha$ is in the kernel of (\ref{map}), 
then $\delta_{r_i}(\alpha)\in\langle\e_i\rangle$ for $i=1,2,3$, but $\e_0$ is not in
$\langle \e_1,\e_2\rangle$, so we get a contradiction.
Thus we can assume that $\alpha=(z_1,z_2)\in\fH(k)$. 
Then $\delta_{r_1}(\alpha)=z_1$, $\delta_{r_2}(\alpha)=z_2$, 
$\delta_{r_3}(\alpha)=z_1z_2$, and using
 the same assumption we obtain
$\alpha\in\langle\m\rangle$. Thus Condition (D) holds. 

(iv) By \cite[p.~648]{CSS98} this follows from condition (D) verified in (iii) and the fact that
$\delta_{r_{i}}({\bf m})= \varepsilon_{i} \neq 1\in k^\times/k^{\times 2}$.

(v) The residue of $\mathcal B$ at $t=r_i$ is $\e_{i}$, for $i=1,2,3$,
and the residues at all other points of 
$\A^1_k$ are trivial. The residue of $\mathcal B$ at the point of $\P^1_k$ at infinity is trivial because 
$\e_{1}\e_{2}\e_{3}=1\in k^\times/k^{\times 2}$, by the Faddeev reciprocity law
\cite[Theorem 1.5.2]{CTS21}.
An inspection of the fibres of $X' \to \P^1_{k}$ shows that the inverse images of these
residues vanish on $X'$. We thus have ${\mathcal A} \in \Br_\vert(X')\subset\Br(X')$.
If we show that ${\mathcal A} \in \Br(X') \subset \Br(k(X'))$ is not
contained in the image of $\Br(k)$, then (v) follows from (ii).

Let $s=t^2$ and $F=k(s)$. It is clear from (\ref{X'}) that $X'_K=C\times_F K$ where
$C$ the curve of genus 1 over $F$ given by (\ref{X'}) with $t^2$ replaced by $s$.
If $\mathcal A$ comes from some $\mathcal C\in \Br(k)$, then
$\mathcal B-\mathcal C$ is in the kernel of the natural map 
$$\Br(K)\to \Br(C_K)\hookrightarrow \Br(K(C_K))=\Br(k(X')).$$
We note that $C/F$ satisfies the conditions of Lemma \ref{j} below.
Indeed, $C$ is given by two simultaneously diagonal quadratic forms, so 
the Jacobian $J$ of $C$ satisfies $J(F)[2]\simeq(\Z/2)^2$. Moreover, we have $2[C]=0$
in $\H^1(F,J)$, whereas $[C]\neq 0$ because $[C_K]\neq 0$, as follows from the
fact that $\e_i\neq 1\in k^\times/k^{\times 2}$.
From Lemma \ref{j} below we obtain that $\mathcal B-\mathcal C$ is in the image of 
the restriction map $\Br(F)\to\Br(K)$. But this is not possible, because in this case
the residues of $\mathcal B$ at $r_i$ and $-r_i$ would be equal, which is not true. \hfill $\Box$

\ble \label{j}
Let $F$ be a field and let $K/F$ be a separable quadratic extension. 
Let $C$ be a smooth projective curve of genus $1$ over $F$ with Jacobian $J$ such that 
the order of $[C]\in\H^1(F,J)$ is $2$ and 
the order of $[C_K]\in\H^1(K,J)$ is also $2$. 
Assume that $J(F)[2]=J(K)[2]$ and that the natural
map $J(K)[2]\to J(K)/2$ is an isomorphism.
Then the kernel of the restriction map $\Br(K)\to\Br(C_K)$ is contained in the image of 
the restriction map $\Br(F)\to\Br(K)$.
\ele
{\em Proof.} Let $F^\s$ be a separable closure of $F$ containing $K$. Write 
$\Ga_F=\Gal(F^\s/F)$ and $\Ga_K=\Gal(F^\s/K)$.
From \cite[Proposition 5.4.2]{CTS21} we obtain a commutative diagram with exact rows
$$\xymatrix{\Pic(C_{F^\s})^{\Ga_K}\ar[r]^{\ \ \partial_K}&\Br(K)\ar[r]&\Br(C_K)\\
\Pic(C_{F^\s})^{\Ga_F}\ar[r]^{\ \ \partial_F}\ar[u]&\Br(F)\ar[r]\ar[u]&\Br(C)\ar[u]}$$
Let ${\bf Pic}_{C/F}$ be the Picard scheme of $C$. Thus ${\bf Pic}_{C/F}^1\cong C$, and
since $[C]\in\H^1(F,J)$ has order $2$, we have ${\bf Pic}_{C/F}^2\simeq J$. Thus the degree
map sends $\Pic(C_{F^\s})^{\Ga_F}$ to $2\Z\subset\Z$, so 
$\Pic(C_{F^\s})^{\Ga_F}$ is generated by classes of degree 2. 
A result going back to Lichtenbaum says that 
for every $L\in \Pic(C_{F^\s})^{\Ga_F}$ of degree 2, we have $2\partial(L)=0$,
see, e.g. \cite[Proposition 7.1.15 (i)]{CTS21}.
This implies that $\Im(\partial_F)$ is killed by 2. The same arguments apply to $C_K/K$.
By the commutativity of the diagram it is thus enough to prove that the map 
$\Pic(C_{F^\s})^{\Ga_F}\to \Pic(C_{F^\s})^{\Ga_K}/2$ is surjective.

Let $D_0$ be a class of degree 2 in $\Pic(C_{F^\s})^{\Ga_F}$. Then every
class in $\Pic(C_{F^\s})^{\Ga_K}$ is the sum $nD_0+D$, where 
$D$ is a class of degree 0 in $\Pic(C_{F^\s})^{\Ga_K}$. The degree 0 subgroup of 
 $\Pic(C_{F^\s})^{\Ga_K}$ is canonically identified with $J(K)$. By assumption,
we have $D=2D_1+D_2$, where $D_1\in \Pic(C_{F^\s})^{\Ga_K}$ and
$D_2\in \Pic(C_{F^\s})[2]^{\Ga_K}=\Pic(C_{F^\s})[2]^{\Ga_F}$.
This implies the required surjectivity. \hfill $\Box$

\bco \label{zweidrei}
Let $k=\Q$ and let $X\subset\P^4_\Q$ be a quartic del Pezzo surface given by $(\ref{X})$,
where $a_1a_2a_3r_1r_2r_3\neq 0$ and $r_i\neq\pm r_j$ for $i\neq j$.
Assume that $\e_0,\e_1,\e_2$ are linearly independent in $\Q^\times/\Q^{\times 2}$.
Then the Brauer--Manin obstruction is the only obstruction to the Hasse principle and weak
approximation on $X$, and the only obstruction to consider is that attached
to ${\mathcal A} \in \Br(X')=\Br(X)$.
\eco
{\em Proof.} In view of Theorem \ref{zwei} we can apply Theorem \ref{f}.
Thus $X({\bf A}_\Q)^\Br\neq\emptyset$ implies $X(\Q)\neq\emptyset$. Then,
by the main result of \cite{SS}, the $\Q$-points of $X$ are dense in $X({\bf A}_\Q)^\Br$.
\hfill $\Box$

\bexa{\rm
The non-zero Brauer class can obstruct the Hasse principle. Consider the following
quartic del Pezzo surface $X\subset\P^4_\Q$:
\begin{eqnarray*}
&x_0^2-7x_1^2-2x_2^2+7x_3^2=0,\\
&x_4^2-7x_1^2-8x_2^2+63x_3^2=0.
\end{eqnarray*}
The local invariant of the class $\mathcal A\in\Br(X)$ from 
Theorem \ref{zwei} takes the constant value $1/2$ at the $\Q_2$-points of $X$ 
and the constant value $0$ at $\Q_v$-points for all $v\neq 2$. 
Hence $X$ is a counterexample to the Hasse principle.}
\eexa

\subsection{Intersections of two partially diagonal quadrics}

We now consider quartic del Pezzo surfaces whose characteristic polynomial has 
three rational roots and an irreducible quadratic factor. We would like to have an algebraic
family of such surfaces satisfying the property
that all singular fibres of the associated pencil of genus 1 curves are $k$-rational.
Below is an example of such a family over an open subset of an affine space.

Let $d\in k^\times$, let $a_1,a_2,a_3\in k^\times$, and let $r_1,r_2,r_3\in k^\times$.
Define $$q_i=r_i+\frac{d}{r_i}, \ \ i=1,2,3.$$
The intersection of two quadrics $X\subset \P^4_k$ given by
\begin{eqnarray}\begin{split}
dx_0^2+x_4^2+a_1q_1x_1^2+a_2q_2x_2^2+a_3q_3x_3^2&=0,\\ \label{X1}
x_0x_4+a_1x_1^2+a_2x_2^2+a_3x_3^2&=0.
\end{split}
\end{eqnarray}
is smooth if and only  if
$$r_1,r_2,r_3,d/r_1,d/r_2,d/r_3$$
are all distinct. We assume this from now on. The discriminants of the rank 4 quadratic forms in the
pencil are the following elements of $k^\times/k^{\times 2}$:
$$\e_i=-a_j a_k(q_i-q_j)(q_i-q_k), \ \ i=1,2,3,$$
where $\{i,j,k\}=\{1,2,3\}$, and the class of 
$\e_0=a_1a_2a_3r_1r_2r_3$ in $k(\sqrt{d})^\times/k(\sqrt{d})^{\times 2}$.

Consider the pencil of genus 1 curves on $X$ given by $x_4=tx_0$. As before, let $X'$ be the 
blowing-up of $X$ in the four geometric points of the base locus $x_0=x_4=0$ of this pencil. The projection to
$(x_0:x_4)$ defines a morphism $\pi\colon X'\to\P^1_k$ such that the fibre $X'_t$ is given by
\begin{eqnarray*}
(t^2+d)x_0^2+a_1q_1x_1^2+a_2q_2x_2^2+a_3q_3x_3^2&=0,\\ 
tx_0^2+a_1x_1^2+a_2x_2^2+a_3x_3^2&=0.
\end{eqnarray*}
The singular fibres of $\pi\colon X'\to\P^1_k$ are above the $k$-points $t=r_i, d/r_i$, 
for $i=1,2,3$. Geometrically, each of them consists of two conics meeting transversally in two points.
The field of definition of each component of $X'_{r_i}$ (respectively, $X'_{d/r_i}$) is $k(\sqrt{\e_i})$.

\bpr \label{drei}
{\rm (i)} Assume that the classes of $\e_0, d$ are linearly independent in 
$k^\times/k^{\times 2}$. Assume also that the classes of $\e_1, \e_2$ 
are linearly independent in $k^\times/k^{\times 2}$. Then 
$\H^1(k,\Pic(X_{k^\s}))=\Z/2$ and $\Pic(X)\cong\Z$.

{\rm (ii)} Assume that the classes of $a_1,a_2,a_3$ are linearly independent modulo
the subgroup of $k^\times/k^{\times 2}$ generated by $-1$, $d$, $r_i$ for $i=1,2,3$,
$q_i-q_j$ for $i\neq j$, and $r_i-r_j$ and $r_i-d/r_j$ for $i\neq j$. Then Condition (D) holds.
\epr
{\em Proof.} (i) This is standard, see the references in the proof of Theorem \ref{zwei}.

(ii) Working in $k^\times/k^{\times 2}$, we use the formulae on \cite[p.~620]{CSS98} to obtain
$$c_i-c_j=-a_1a_2a_3(q_i-q_j)(t-r_k)(t-d/r_k), \quad \{i,j,k\}=\{1,2,3\},$$
$$(m_1,m_2)=(\e_1,\e_2).$$
Suppose that $\alpha=(\alpha_1,\alpha_2)$ is in the kernel of (\ref{map}).
Write $\alpha_3=\alpha_1\alpha_2$.
The defining valuation conditions of $\fS$ imply that 
$$\alpha_i=z_i(t-r_j)^{x_j}(t-d/r_j)^{y_j}(t-r_k)^{x_k}(t-d/r_k)^{y_k},$$
with $z_1,z_2\in k^\times$, $x_i,y_i\in\Z/2$, and $\{i,j,k\}=\{1,2,3\}$.
The condition $\alpha\in \fS_0$ implies that the degree in $t$ of each coordinate
is even, giving $x_1+y_1=x_2+y_2=x_3+y_3$. 

We now work in $k^\times/\langle G,k^{\times 2}\rangle$, where $G$ is
generated by the elements mentioned in (ii). Write $z_3=z_1z_2$.
Using \cite[Lemma 2.2.1 (i)]{CSS98} we obtain 
$$\delta_{r_i}(\alpha)=z_i(a_1a_2a_3)^{x_i}, \quad 
\delta_{d/r_i}(\alpha)=z_i(a_1a_2a_3)^{y_i}, \quad i=1,2,3.$$
Thus we must have
$\delta_{r_i}(\alpha)\delta_{d/r_i}(\alpha)=(a_1a_2a_3)^{x_i+y_i}\in\langle a_ja_k\rangle$.
This implies $x_i=y_i$ for $i=1,2,3$. Modulo the classes of 2-torsion points it remains to deal with
$$\alpha=(z_1(t-r_3)(t-d/r_3),z_2(t-r_3)(t-d/r_3)).$$
Working in $k^\times/\langle G,k^{\times 2}\rangle$ we obtain
$$\delta_{r_1}(\alpha)=z_1, \quad \delta_{r_2}(\alpha)=z_2, \quad 
\delta_{r_3}(\alpha)=z_1z_2a_1a_2a_3.$$
The product of the three terms is $a_1a_2a_3$ which under the assumption of (ii) 
is not compatible with the condition 
$\delta_{r_i}(\alpha)\in\langle a_ja_k\rangle$.

Thus we may assume that $\alpha=(z_1,z_2)\in\fH(k)$. We now have
$z_i\in \langle \e_i\rangle\subset k^\times/k^{\times 2}$, for $i=1,2,3$.
Since $a_1,a_2,a_3$ are linearly independent modulo $G$, the classes $\e_1$
and $\e_2$ are linearly independent
in $k^\times/k^{\times 2}$. This implies $\alpha\in\langle\m\rangle$, proving (ii). \hfill $\Box$

\bco
Let $k=\Q$, and let $X$ be a quartic del Pezzo surface given by $(\ref{X1})$ and
satisfying assumptions {\rm (i)} and {\rm (ii)} of Proposition \ref{drei}.
Then the Brauer--Manin obstruction is the only obstruction to the Hasse principle and weak
approximation on $X$.
\eco
{\em Proof.} In view of Proposition \ref{drei} we can apply Theorem \ref{f}.
Thus $X({\bf A}_\Q)^\Br\neq\emptyset$ implies $X(\Q)\neq\emptyset$. In this case
the main result of \cite{SS} says that the $\Q$-points of $X$ are dense in $X({\bf A}_\Q)^\Br$.
\hfill $\Box$

\medskip

We leave it to the interested reader to work out the analogues of
Theorem \ref{zwei} (iv), (v) in the partially diagonal case.

\bigskip

\noindent Universit\'e Paris-Saclay, CNRS, Laboratoire de math\'ematiques d'Orsay, 91405, Orsay, France.

\texttt{jlct@math.u-psud.fr}

\bigskip

\noindent Department of Mathematics, 
South Kensington Campus,
Imperial College London,
SW7~2AZ United Kingdom \  \ and \  \ 
Institute for the Information Transmission Problems,
Russian Academy of Sciences,
Moscow, 127994 Russia

\texttt{a.skorobogatov@imperial.ac.uk}

\end{document}